\documentclass[12pt,a4paper]{amsart}
\usepackage{amsmath}
\usepackage{amssymb}
\usepackage{mathrsfs}
\usepackage[protrusion=true,expansion=false]{microtype}
\usepackage{url}

\providecommand{\href}[2]{#2}

\newtheorem{theorem}{Theorem}[section]
\newtheorem{claim}[theorem]{Claim}

\newtheorem{lemma}[theorem]{Lemma}
\newtheorem{proposition}[theorem]{Proposition}
\newtheorem{conclusion}[theorem]{Conclusion}
\newtheorem{observation}[theorem]{Observation}
\newtheorem{corollary}[theorem]{Corollary}

\theoremstyle{definition}
\newtheorem{definition}[theorem]{Definition}

\newtheorem{discussion}[theorem]{Discussion}

\newtheorem{hypothesis}[theorem]{Hypothesis}

\theoremstyle{remark}
\newtheorem{remark}[theorem]{Remark}
\newtheorem{question}[theorem]{Question}
\newtheorem{notation}[theorem]{Notation}

\newcommand{\pcf}{\operatorname{pcf}}
\newcommand{\Reg}{\operatorname{Reg}}
\newcommand{\tcf}{\operatorname{tcf}}
\newcommand{\rest}{{\restriction}}

\newcommand{\cA}{{\mathscr A}}
\newcommand{\cB}{{\mathscr B}}
\newcommand{\gb}{{\mathfrak b}}
\newcommand{\gc}{{\mathfrak c}}
\newcommand{\ga}{{\mathfrak a}}
\newcommand{\cC}{{\mathscr C}}
\newcommand{\cD}{{\mathscr D}}
\newcommand{\gd}{{\mathfrak d\/}}
\newcommand{\cH}{{\mathscr H}}
\newcommand{\cF}{{\mathscr F}}
\newcommand{\cG}{{\mathscr G}}
\newcommand{\cK}{{\mathscr K}}
\newcommand{\cP}{{\mathscr P}}
\newcommand{\cS}{{\mathscr S}}
\newcommand{\cU}{{\mathscr U}}
\newcommand{\cX}{{\mathscr X}}
\newcommand{\cf}{\operatorname{cf}}

\newenvironment{PROOF}[2][\proofname.]
   {\begin{proof}[#1]\renewcommand{\qedsymbol}{\textsquare$_{\rm #2}$}}
   {\end{proof}}

\begin{document}

\title{PCF and Fodor's Lemma on Products of Regular Cardinals}
\author {Mohammad Golshani}
\address{School of Mathematics\\
 Institute for Research in Fundamental Sciences (IPM)\\
  P.O. Box:
19395-5746\\
 Tehran-Iran.}
\email{golshani.m@gmail.com}
\urladdr{http://math.ipm.ac.ir/~golshani/}

\author {Saharon Shelah}
\address{Einstein Institute of Mathematics\\
Edmond J. Safra Campus, Givat Ram\\
The Hebrew University of Jerusalem\\
Jerusalem, 91904, Israel\\
 and \\
 Department of Mathematics\\
 Hill Center - Busch Campus \\
 Rutgers, The State University of New Jersey \\
 110 Frelinghuysen Road \\
 Piscataway, NJ 08854-8019 USA}
\email{shelah@math.huji.ac.il}
\urladdr{http://shelah.logic.at}
\thanks{The first author's research has been supported by a grant from IPM (No. 1405030417). The
		second author's research was partially supported by ISF 2320/23: The Israel Science Foundation (ISF) (2023-2027).
This is publication number 1282 of the second author.}




\begin{abstract}
Let $\ga$ be a progressive set of regular cardinals with
$\ga=\pcf(\ga)$, and let $\kappa$ be regular with
$|\pcf(\ga)|<\kappa<\min(\ga)$.  Motivated by a question of Kojman,
we study analogues of club and stationary subsets of the product
$\Pi\ga$ and their relation to Fodor's lemma.  We introduce two natural notions of
club and show  that the filters generated by these two
notions coincide.
We then prove Fodor-type results for stationary subsets of $\Pi\ga$.
\end{abstract}

\maketitle
\numberwithin{equation}{section}
\setcounter{section}{-1}

\section{Introduction}
\label{intro}

Fodor's lemma is one of the basic results in set theory.  In its classical form, it says that if $S$ is a stationary
subset of a regular uncountable cardinal and $F$ is a regressive function on $S$,
then $F$ is constant on a stationary subset of $S$.
 Motivated by a
question of Kojman,\footnote{The question was asked by Kojman from the second author.} we
investigate an analogue of this phenomenon for products of
regular cardinals arising in pcf theory. A simple version of Fodor lemma for products is proved in \cite[Lemma 2.9]{kojman}.
We work in the standard pcf framework; see, for example,
\cite{Sh:g,Sh:430,Sh:506}.  Let $\ga$ be a progressive set of regular
cardinals and,  assume that
$
\ga=\pcf(\ga).
$
Let $\kappa$ be a regular cardinal such that
$
|\pcf(\ga)|<\kappa<\min(\ga),
$
and
$
\lambda_\ga=\max\pcf(\ga).
$
We introduce two natural notions of club in $\Pi\ga$.  In both cases a club
is required to be cofinal in the point-wise order.  A club$^1$ is closed
under coordinate-wise limits of weakly increasing sequences of length
$\kappa$, whereas a club$^2$ is required to be closed under such limits
for strictly increasing sequences.  We denote the corresponding filters
by
$
D^1_{\ga,\kappa}$
and
$D^2_{\ga,\kappa}$
respectively.
A subset of $\Pi\ga$ is stationary when it is positive with respect to
the relevant filter.  In Theorem ~\ref{1.8}, we show that
$
D^1_{\ga,\kappa}=D^2_{\ga,\kappa},
$
indeed, every club$^2$ contains a club$^1$.

For the applications to regressive maps we introduce \emph{reasonable
clubs}.  Roughly, a reasonable club coherently orders the restrictions of
its members to every sub-product modulo the corresponding pcf ideal and
ensures that bounded initial segments have the expected small
cardinality.  In Theorem~\ref{1n.14} we show that reasonable clubs exist.
We first obtain a direct analogue of Fodor's lemma at the least
coordinate.  Suppose that $\cS\subseteq\Pi\ga$ is stationary,
$\theta=\min(\ga)$, and $F:\cS\longrightarrow\theta$ satisfies
$
F(f)<f(\theta)$ for every $f\in\cS.$
In Theorem~\ref{c4} we show that there is a $\gamma<\theta$ such that
$
\cS_\gamma=\{f\in\cS:F(f)=\gamma\}
$
is stationary.
For an arbitrary $\theta\in\ga$, we prove in  Theorem~\ref{c9}
a bounded version of this result.  In Theorem \ref{d13} we prove an unconditional version of Fodor theorem
for what we call cofianl admissible cut systems.

\section{Some pcf Theory}
\label{somepcf}

We begin by fixing the pcf assumptions and notation used throughout the
paper.  For a set $\ga$ of cardinals, write
$
\Pi\ga=\prod_{\theta\in\ga}\theta.
$
Recall that a set of regular cardinals is \emph{progressive} when its
cardinality is smaller than its least member.

\begin{hypothesis}
\label{1.6}
\begin{enumerate}
\item[$(a)$] $\ga\subseteq\Reg$; where $\Reg$ is the class of
regular cardinals.

\item[$(b)$] $\ga=\pcf(\ga)$ and
$
|\pcf(\ga)|<\kappa=\cf(\kappa)<\min(\ga).
$

\item[$(c)$]
$
\lambda[\ga]=\lambda_\ga:=\max\pcf(\ga).
$

\item[$(d)$] $J_{\leq\theta}[\ga]$ abbreviates
$J_{<\theta^+}[\ga]$.
\end{enumerate}
\end{hypothesis}

The next standard pcf fact supplies the coherent generators used in all
subsequent constructions.

\begin{lemma}
\label{j0.1}
 There is a sequence
\[
\bar{\gb}=\langle\gb_\theta:
\theta\in\pcf(\ga)\rangle
\]
with the following properties.
\begin{enumerate}
\item[$(a)$] \emph{Generating:} for every
$\theta\in\pcf(\ga)$,
$
J_{\leq\theta}[\ga]
=J_{<\theta}[\ga]+\gb_\theta;
$
Thus $\gb_\theta$ is the generator at $\theta$.  Moreover, for every
$\theta\in\pcf(\ga)$, the ideal
$J_{<\theta}[\ga]$ is generated by
$
\{\gb_\partial:\partial\in\ga\cap\theta\}.
$

\item[$(b)$] \emph{Smooth:} if $\partial\in\gb_\theta$, then
$\gb_\partial\subseteq\gb_\theta$.

\item[$(c)$] \emph{Closed:} $\pcf(\gb_\theta)=\gb_\theta$.

\item[$(d)$] If $\emptyset\ne\gc\subseteq\ga$, then there is a finite
set $\Theta\subseteq\pcf(\gc)$ such that
$
\gc\subseteq\gb_\Theta:=
\bigcup\{\gb_\partial:\partial\in\Theta\}
$
 and
$\max(\Theta)=\max\pcf(\gc).$
\item[$(e)$]     $\gb_{\lambda_\ga}=\ga$.
\end{enumerate}
\end{lemma}

\begin{proof}
By \cite[Claim~6.7]{Sh:430}, choose a smooth closed generating sequence.
Since $\ga=\pcf(\ga)$, its closedness gives (c). The generating
property gives $\theta\in\gb_\theta\subseteq\theta+1$, since
$\{\theta\}\in J_{\leq\theta}[\ga]\backslash J_{<\theta}[\ga]$
and $\gb_\theta\in J_{\leq\theta}[\ga]$. We may take
$\gb_{\lambda_\ga}=\ga$.

For (d), set $\sigma=\max\pcf(\gc)$. By the generating property,
$\gc\backslash\gb_\sigma\in J_{<\sigma}[\ga]$. If this set is nonempty,
apply the same argument to it. The largest members of the corresponding
pcf sets strictly decrease, so $\gc\subseteq\gb_\Theta$ for a finite
set $\Theta$ with $\max(\Theta)=\max\pcf(\gc)$. By monotonicity,
$\Theta\subseteq\pcf(\gc)$, proving (d). For $\gc\in J_{<\theta}[\ga]$,
we have $\Theta\subseteq\ga\cap\theta$, which gives the last part of (a).
\end{proof}

\begin{hypothesis}
\label{1.61}
for the rest of this paper, we fix
 a smooth closed generating sequence
$\bar{\gb}$ as in Lemma~\ref{j0.1},  so that
$\theta\in\gb_\theta\subseteq\theta+1.$
For every finite
$\Theta\subseteq\pcf(\ga)$, let
\[
\gb_\Theta:=\bigcup\{\gb_\theta:\theta\in\Theta\}.
\]
In particular, $\gb_{\lambda_\ga}=\ga$.
\end{hypothesis}

The following lemma will be
used repeatedly.

\begin{lemma}
\label{j0.15}
Suppose $\gc,\gd\subseteq\ga$,  $\tau$ is a  regular cardinal, and
$X\subseteq\gc\cap\gd$.  Then
\[
X\in J_{<\tau}[\gc]
\quad\Longleftrightarrow\quad
X\in J_{<\tau}[\gd]
\quad\Longleftrightarrow\quad
X\in J_{<\tau}[\ga].
\tag{1.1}
\]
In particular, the restrictions of the three ideals to
$\gc\cap\gd$ agree.
If $\emptyset\ne\gc\subseteq\ga$ and
$
\sigma=\max\pcf(\gc),
$
then $\sigma\in\ga$ and
\begin{align}
\gc\backslash\gb_\sigma&\in J_{<\sigma}[\gc],
\tag{1.2}\\
\gc\cap\gb_\sigma&\in J^+_{<\sigma}[\gc].
\tag{1.3}
\end{align}
Moreover, for every $X\subseteq\gc\cap\gb_\sigma$,
\[
X\in J_{<\sigma}[\gc]
\quad\Longleftrightarrow\quad
X\in J_{<\sigma}[\gb_\sigma].
\tag{1.4}
\]
\end{lemma}

\begin{proof}
For a progressive set $\mathfrak x$ of regular cardinals, we have
\[
J_{<\tau}[\mathfrak x]
=\{Y\subseteq\mathfrak x:\pcf(Y)\subseteq\tau\}.
\tag{1.5}
\]
In particular, for nonempty $Y$, this is equivalent to
$\max\pcf(Y)<\tau$.  This immediately proves (1.1) and (1.4).
Now let $\sigma=\max\pcf(\gc)$.  By monotonicity,
$\sigma\in\pcf(\gc)\subseteq\pcf(\ga)=\ga$.  Moreover,
$
\gc\in J_{\leq\sigma}[\ga]\backslash J_{<\sigma}[\ga].
$
By the generating property
$J_{\leq\sigma}[\ga]=J_{<\sigma}[\ga]+\gb_\sigma$, hence
$\gc\backslash\gb_\sigma\in J_{<\sigma}[\ga]$.  Equation (1.1)
gives (1.2).  If $\gc\cap\gb_\sigma$ were also small, then
$\gc$ would be the union of two members of $J_{<\sigma}[\gc]$,
contrary to $\sigma\in\pcf(\gc)$.  This proves (1.3).

In particular, if $X\in J_{<\theta}[\gb_\theta]$, there is a finite
$\Theta\subseteq\gb_\theta\cap\theta$ such that $X\subseteq\gb_\Theta$.
For $X\ne\emptyset$, apply Lemma~\ref{j0.1}(d), since
$\pcf(X)\subseteq\pcf(\gb_\theta)=\gb_\theta$ and $\max\pcf(X)<\theta$.
\end{proof}

\begin{notation}
\label{j0.2}
\begin{enumerate}
\item[$(a)$] For regular $\kappa\leq\lambda$, let
$
S^\lambda_\kappa=
\{\delta<\lambda:\cf(\delta)=\kappa\}.
$

\item[$(b)$] If $J$ is an ideal on $\ga$ and
$f,g\in\Pi\ga$, then
\begin{itemize}
\item
$f\leq_J g
\quad\Longleftrightarrow\quad
\{\theta\in\ga:f(\theta)>g(\theta)\}\in J,
$
\item
$
f<_J g
\quad\Longleftrightarrow\quad
\{\theta\in\ga:f(\theta)\geq g(\theta)\}\in J.
$
\item
$f=_Jg
\quad\Longleftrightarrow\quad
\{\theta\in\ga:f(\theta)\ne g(\theta)\}\in J.
$

\end{itemize}
When $J=\{\emptyset\}$, we omit the subscript.
\end{enumerate}
\end{notation}

Recall that $g\in\Pi\ga$ is an \emph{exact upper bound}, abbreviated
e.u.b., of a sequence $\langle f_\alpha:\alpha<\delta\rangle$ modulo
$J$ if $f_\alpha\leq_J g$ for every $\alpha<\delta$ and, whenever
$h<_Jg$, there is an $\alpha<\delta$ such that $h<_Jf_\alpha$.
The next lemma states the uniqueness of exact upper bounds.
\begin{lemma}
\label{j0.25}
Let $\delta$ be a limit ordinal and let
$\langle f_\alpha:\alpha<\delta\rangle$ be strictly
$<_J$-increasing.  If $g_0$ and $g_1$ are exact upper bounds of this
sequence modulo $J$, then $g_0={}_Jg_1$.
\end{lemma}
\begin{definition}
\label{1.7.3}
Suppose
$
\bar f=\langle f_\alpha:\alpha<\lambda_\ga\rangle
$
is a $<_{J_{<\lambda_\ga}[\ga]}$-increasing cofinal sequence in
$\Pi\ga$.
\begin{enumerate}
\item[$(a)$] Let $\delta<\lambda_\ga$ be a limit ordinal.  A pair
$(\gb_*,\bar\alpha)$ is a \emph{witness for $(\bar f,\delta)$}, if
$
\gb_*\in J_{<\lambda_\ga}[\ga],
$
 $\bar\alpha=\langle\alpha_\zeta:\zeta<\kappa\rangle$ is increasing
and cofinal in $\delta$, and
$
\langle f_{\alpha_\zeta}\rest(\ga\backslash\gb_*):
\zeta<\kappa\rangle
$
is point-wise increasing.

\item[$(b)$] Let $\flat(\bar f)$ be the set of all limit ordinals
$\delta<\lambda_\ga$ such that $\bar f\rest\delta$ has an e.u.b.
modulo $J_{<\lambda_\ga}[\ga]$ and there is a witness for
$(\bar f,\delta)$.

\item[$(c)$] Let
$
\flat_\kappa(\bar f)=
\flat(\bar f)\cap S^{\lambda_\ga}_\kappa.
$

\item[$(d)$] If $\ga_1\subseteq\ga_2$ and
$\cF\subseteq\Pi\ga_2$, let
$
\cF\rest\ga_1=
\{f\rest\ga_1:f\in\cF\}.
$

\item[$(e)$] If $\cF\subseteq\Pi\ga$ is cofinal and
$\theta\in\ga$, let
\[
E_{\cF,\theta}=E_\theta[\cF]:=
\{(f_1,f_2)\in\cF^2:
f_1\rest(\ga\backslash\theta)=
f_2\rest(\ga\backslash\theta)\}.
\]
When $\cF$ is clear from the context, we may omit it.
\end{enumerate}
\end{definition}

In the following lemma, we show that we can get  normalization and exact-upper-bound
continuity simultaneously.

\begin{lemma}
\label{1.7}
Suppose $\emptyset\ne\gb\subseteq\ga$,
$\pcf(\gb)=\gb$, and set
$
\lambda=\max\gb,$ and
$J=J_{<\lambda}[\gb].$
Then there is a sequence
$\bar f=\langle f_\alpha:\alpha<\lambda\rangle$ satisfying
$\circledast^{\gb}_{\bar f}$, where:
\begin{enumerate}
\item[$(a)$] $f_\alpha\in\Pi\gb$ for every $\alpha<\lambda$;

\item[$(b)$] $\bar f$ is
$<_{J}$-increasing and cofinal in $\Pi\gb$;

\item[$(c)$] if $\delta<\lambda$ is a limit ordinal and
$\bar f\rest\delta$ has an e.u.b. modulo $J$, then $f_\delta$ is
an e.u.b. of $\bar f\rest\delta$ modulo $J$;

\item[$(d)$] $f_\alpha(\lambda)=\alpha$ for every $\alpha<\lambda$.
\end{enumerate}
\end{lemma}

\begin{proof}
By \cite{Sh:g},
$\cf(\Pi\gb/J)=\lambda$
and
$(\Pi\gb,\leq_J)$ is $\lambda$-directed.
  Fix a
$<_J$-increasing cofinal sequence
$
\bar q=\langle q_\xi:\xi<\lambda\rangle$
in $\Pi\gb.$
Let
$s:\lambda\longrightarrow\lambda$ be a strictly increasing map whose values are successor
ordinals and
\[
q_\xi(\lambda)<s(\xi)
\qquad(\xi<\lambda).
\tag{1.6}
\]
We construct $\bar f=\langle f_\alpha:\alpha<\lambda\rangle$ by
induction. Thus suppose that $\alpha<\lambda$ and $\bar f\upharpoonright \alpha$ is defined.
If $\alpha$ is a nonzero limit ordinal and $\bar f\upharpoonright \alpha$  has
an e.u.b. $h\in\Pi\gb$ modulo $J$, set
\[
f_\alpha(\rho)=
\begin{cases}
\alpha,&\rho=\lambda,\\
h(\rho),&\rho\in\gb\backslash\{\lambda\}.
\end{cases}
\tag{1.7}
\]
Otherwise,  use the $\lambda$-directedness of
$(\Pi\gb,\leq_J)$ and let $h_\alpha$ be a common upper bound of
$
\{f_\beta:\beta<\alpha\}
\cup\{q_\xi:s(\xi)=\alpha\}.
$
  Define
\[
f_\alpha(\rho)=
\begin{cases}
\alpha,&\rho=\lambda,\\
h_\alpha(\rho)+1,&\rho\in\gb\backslash\{\lambda\}.
\end{cases}
\tag{1.8}
\]
We first show that $f_\beta<_Jf_\alpha$ for $\beta < \alpha$.
There are two cases.
If (1.8) holds, then clearly
\[
f_\beta<_Jf_\alpha\qquad(\beta<\alpha).
\tag{1.9}
\]
Similarly, by (1.6), we have
\[
q_\xi<_Jf_{s(\xi)}
\qquad(\xi<\lambda).
\tag{1.10}
\]
Now suppose that (1.7) holds.  Since $\{\lambda\}$ is $J$-positive and
$h$ is a $\leq_J$-upper bound of all $f_\beta$, we have
\[
h(\lambda)\geq\sup_{\beta<\alpha}f_\beta(\lambda)=\alpha.
\tag{1.11}
\]
Thus $f_\alpha\leq h$ pointwise.  For each $\beta<\alpha$, choose
$\gamma$ with $\beta<\gamma<\alpha$.  Then
$f_\beta<_Jf_\gamma\leq_Jh$, so $f_\beta<_Jh$.
Since $h$ and $f_\alpha$ agree on $\gb\backslash\{\lambda\}$ and
$f_\beta(\lambda)=\beta<\alpha=f_\alpha(\lambda)$, we have
$f_\beta<_Jf_\alpha$.
By (1.9) and (1.10), the resulting sequence is
$<_J$-increasing and cofinal.  The construction gives clause $(d)$.
It remains to verify clause (c). Thus suppose that $\alpha < \lambda$ is a limit ordinal and $\bar f \rest\alpha$ has an e.u.b. $h$ modulo $J$. We show that $f_\alpha$ is an e.u.b. of $\bar f \rest\alpha$ modulo $J$.  Thus suppose that
$w<_Jf_\alpha$. Then by (1.7), $f_\alpha\leq h$ point-wise, and hence  $w<_Jh$.
Exactness of $h$ supplies $\beta<\alpha$ such that
$w<_Jf_\beta$.  Hence $f_\alpha$ is itself an exact upper bound of
the initial segment.
  Thus $\bar f$
satisfies $\circledast^{\gb}_{\bar f}$.
\end{proof}
The following easy observation shows that $\flat_\kappa(\bar f)$ is independent of the chosen scale modulo
the club filter on $\lambda_\ga$.

\begin{observation}
\label{1.7.4}
Let $J=J_{<\lambda_\ga}[\ga]$.
\begin{enumerate}
\item Suppose that $\bar f^1$ and $\bar f^2$ satisfy
Lemma~\ref{1.7}$(a)$--$(b)$ for $\gb=\ga$. Then there is a club
$C\subseteq\lambda_\ga$ such that
$
\flat_\kappa(\bar f^1)\cap C=
\flat_\kappa(\bar f^2)\cap C.
$

\item Suppose that $\bar f$ satisfies Lemma~\ref{1.7}$(a)$--$(b)$
for $\gb=\ga$. For $\delta\in S^{\lambda_\ga}_\kappa$,
$\delta\in\flat_\kappa(\bar f)$ if and only if $\bar f\rest\delta$ has
an e.u.b. $h$ modulo $J$ such that
\[
\{\rho\in\ga:\cf(h(\rho))\ne\kappa\}\in J.
\]
\end{enumerate}
\end{observation}

\begin{proof}
For (1), suppose the scales $\bar f^1$ and $\bar f^2$ are given.
Choose increasing maps
$r_1,r_2:\lambda_\ga\longrightarrow\lambda_\ga$ so that
$
f^1_\alpha<_J f^2_{r_1(\alpha)}$
and
$f^2_\alpha<_J f^1_{r_2(\alpha)}
$
for every $\alpha<\lambda_\ga$.  Let $C$ be the club of ordinals closed
under both maps. For $\delta\in C$, the two initial segments of length
$\delta$ are mutually cofinal modulo $J$ and hence have the same e.u.b.'s
modulo $J$. By (2),
$\delta\in\flat_\kappa(\bar f^1)$ if and only if
$\delta\in\flat_\kappa(\bar f^2)$.

For (2), let $(\gb_*,\bar\alpha)$ be a witness for
$(\bar f,\delta)$. By taking a cofinal subsequence, we may assume that
the $\alpha_i$ are strictly increasing.
For each $i<\kappa$, choose a finite $\Theta_i\subseteq\ga\cap\lambda_\ga$
such that $f_{\alpha_i}<f_{\alpha_{i+1}}$ point-wise outside
$\gb_{\Theta_i}$. There is an unbounded $I\subseteq\kappa$ on
which $\Theta_i$ is constant, say $\Theta_i=\Theta$. Then
$\langle f_{\alpha_i}:i\in I\rangle$ is point-wise strictly increasing
outside $\gb_*\cup\gb_\Theta$. Let $h$ be its coordinate-wise supremum.
It belongs to $\Pi\ga$ since $\kappa<\min(\ga)$, and
$\cf(h(\rho))=\kappa$ outside $\gb_*\cup\gb_\Theta$.
It is an upper bound modulo $J$ by the cofinality of
$\langle\alpha_i:i\in I\rangle$ in $\delta$. If $w<_Jh$, since
$|\ga|<\kappa$, one $i\in I$ satisfies $w(\rho)<f_{\alpha_i}(\rho)$
at every $\rho$ outside $\gb_*\cup\gb_\Theta$ where $w(\rho)<h(\rho)$.
Thus $h$ is an e.u.b. modulo $J$.

Conversely, given such an $h$, choose $\langle x_i:i<\kappa\rangle$
which is strictly increasing to $h(\rho)$ at each $\rho$ where
$\cf(h(\rho))=\kappa$, with $x_i(\rho)=0$ otherwise.
For every $i<\kappa$, exactness gives $\alpha<\delta$ with
$x_i<_J f_\alpha$. For every $\alpha<\delta$, $f_\alpha<_J h$ since
$\delta$ is a limit and $\bar f$ is $<_J$-increasing. Since
$|\ga|<\kappa$, there is an $i<\kappa$ with $f_\alpha<_J x_i$.
Recursively choose increasing $i_\zeta<\kappa$ and increasing
$\alpha_\zeta<\delta$, cofinal in $\delta$, so that
\[
x_{i_\zeta}<_J f_{\alpha_\zeta}<_J x_{i_{\zeta+1}}
\qquad(\zeta<\kappa).
\]
For each $\zeta<\kappa$, both hold point-wise outside $\gb_{\Theta_\zeta}$
for some finite $\Theta_\zeta\subseteq\ga\cap\lambda_\ga$.
On an unbounded $I\subseteq\kappa$ these finite sets are equal to
some $\Theta$. Then $(\gb_\Theta,\langle\alpha_\zeta:\zeta\in I\rangle)$
is a witness for $(\bar f,\delta)$.
\end{proof}

\section{Weakly and strictly closed clubs}

For $f,g\in\Pi\ga$, define
\[
f<^1g
\quad\Longleftrightarrow\quad
(\forall\theta\in\ga)\bigl(f(\theta)\leq g(\theta)\bigr),
\]
and
\[
f<^2g
\quad\Longleftrightarrow\quad
(\forall\theta\in\ga)\bigl(f(\theta)<g(\theta)\bigr).
\]
\begin{definition}
\label{1.2}
Let $\ell\in\{1,2\}$.  A set $\cF\subseteq\Pi\ga$ is an
\emph{$(\ga,\kappa)$-club$^\ell$} if:
\begin{enumerate}
\item[$(a)$] $\cF$ is cofinal in the pointwise order: for every
$g\in\Pi\ga$ there is an $f\in\cF$ such that $g<^2f$;

\item[$(b)$] $\cF$ is $\kappa$-closed with respect to $<^\ell$:
if $\langle f_i:i<\kappa\rangle$ is a $<^\ell$-increasing
sequence of members of $\cF$, then $\lim_{i<\kappa}f_i \in \cF$, where
$\lim_{i<\kappa}f_i$ is the
 coordinate-wise limit of the sequence defined by
$
\left(\lim_{i<\kappa}f_i\right)(\theta)
=\sup_{i<\kappa}f_i(\theta).
$
\end{enumerate}

Note that the limit belongs to $\Pi\ga$ because
$\kappa<\min(\ga)$ and every member of $\ga$ is regular.
Let
\[
D^\ell_{\ga,\kappa}=
\{X\subseteq\Pi\ga:X\text{ contains an }
(\ga,\kappa)\text{-club}^\ell\}.
\]
A set $S\subseteq\Pi\ga$ is
\emph{$(\ga,\kappa)$-stationary$^\ell$} if it is positive with
respect to $D^\ell_{\ga,\kappa}$, equivalently, if it meets every
$(\ga,\kappa)$-club$^\ell$.  When no ambiguity is possible, we omit
$\ga$, $\kappa$, or $\ell$ from the terminology.
\end{definition}

\begin{observation}
\label{1.5}
For each $\ell\in\{1,2\}$:
\begin{enumerate}
\item Every $(\ga,\kappa)$-club$^1$ is an
$(\ga,\kappa)$-club$^2$.  Consequently,
$
D^1_{\ga,\kappa}\subseteq D^2_{\ga,\kappa}.
$

\item If $\tau<\min(\ga)$ and
$\langle\cF_\xi:\xi<\tau\rangle$ is a family of
$(\ga,\kappa)$-club$^\ell$ sets, then
$
\bigcap_{\xi<\tau}\cF_\xi
$
is  an $(\ga,\kappa)$-club$^\ell$.

\item  $D^\ell_{\ga,\kappa}$ is a
$\min(\ga)$-complete filter on $\Pi\ga$.
\end{enumerate}
\end{observation}

\begin{proof}
$(1)$: It is immediate.

$(2)$:  Closure of the intersection is immediate, so it
suffices to prove cofinality.  For every $\xi<\tau$, choose a function
$
T_\xi:\Pi\ga\longrightarrow\cF_\xi
$
such that $g<^2T_\xi(g)$ for every $g\in\Pi\ga$.  Define
$T:\Pi\ga\longrightarrow\Pi\ga$ coordinate-wise by
\[
T(g)(\theta)=
\sup\{T_\xi(g)(\theta)+1:\xi<\tau\}.
\]

Now suppose $g\in\Pi\ga$. We construct a point-wise strictly increasing sequence
$\langle g_i:i<\kappa\rangle$ such that:
\begin{itemize}
\item $g_0=g+1$;

\item $g_{i+1}>^2T(g_i)$;

\item at limit stage $i$, $g_i=\lim_{j<i}g_j+1$
\end{itemize}
Finally let
$
h=\lim_{i<\kappa}g_i.
$
For a fixed $\xi<\tau$, the sequence
$\langle T_\xi(g_i):i<\kappa\rangle$ consists of members of
$\cF_\xi$, is point-wise strictly increasing, and since $g_i<^2T_\xi(g_i)<^2g_{i+1}$, it  has limit $h$.
It follows that $h\in\cF_\xi$ whether $\ell=1$ or $\ell=2$.
Since this holds for every $\xi<\tau$ and $g<^2h$, the intersection
is cofinal.

(3): Follows from (2).
\end{proof}

\medskip
\noindent
\begin{lemma}
\label{A preliminary good-representative lemma}
Assume $\bar f^\theta=\langle f^\theta_\alpha:\alpha<\theta\rangle$
satisfies $\circledast^{\gb_\theta}_{\bar f^\theta}$,
$u\in\Pi\gb_\theta$,  $\eta<\theta$, and let
$E\subseteq\theta$ be club.  Then there are
$
\delta\in E\cap\flat_\kappa(\bar f^\theta)$
and
$v\in\Pi\gb_\theta
$
such that $\eta<\delta$, $u<^2v$, and
$v=_{J_\theta}f^\theta_\delta$, where $J_\theta=J_{<\theta}[\gb_\theta]$.
\end{lemma}
\begin{proof}
We recursively choose
\[
\langle x_i,\alpha_i,v_i,\Theta_i:i<\kappa\rangle
\]
so that:
\begin{enumerate}
\item the $\alpha_i$ are strictly increasing members of $E$ above
$\eta$,
\item $x_0>^2u$,
\item $x_i<_{J_\theta}f^\theta_{\alpha_i}$,
\item $\Theta_i\subseteq\gb_\theta\cap\theta$ is finite,
\item $
\{\rho\in\gb_\theta:x_i(\rho)\geq
f^\theta_{\alpha_i}(\rho)\}\subseteq\gb_{\Theta_i}.
$
\end{enumerate}
Put
\[
v_i(\rho)=
\begin{cases}
f^\theta_{\alpha_i}(\rho),&
\rho\notin\gb_{\Theta_i},\\
\max\{f^\theta_{\alpha_i}(\rho),x_i(\rho)+1\},&
\rho\in\gb_{\Theta_i},
\end{cases}
\]
and choose $x_{i+1}>^2v_i$, and at limit stage $i$,  set $x_i=\lim_{j<i}x_j+1$.  The construction is
possible because $\bar f^\theta$ is cofinal modulo $J_\theta$ and
$\kappa<\min(\gb_\theta)$.
Since $|[\pcf(\ga)]^{<\omega}|< \kappa$, for
some finite $\Theta$ the set
\[
I=\{i<\kappa:\Theta_i=\Theta\}
\]
is unbounded in $\kappa$.  Let
$\delta=\sup_{i<\kappa}\alpha_i$.  Since $E$ is closed,
$\delta\in E\cap S^\theta_\kappa$.  On
$\gb_\theta\backslash\gb_\Theta$, the sequence
$\langle f^\theta_{\alpha_i}:i\in I\rangle$ agrees with the
point-wise increasing sequence $\langle v_i:i\in I\rangle$.
Thus $(\gb_\Theta,\langle\alpha_i:i\in I\rangle)$ is a witness for
$(\bar f^\theta,\delta)$.

Let $v=\lim_{i<\kappa}v_i$.  It is an exact upper bound of
$\bar f^\theta\rest\delta$ modulo $J_\theta$.  It is an upper bound
because the $\alpha_i$ are cofinal in $\delta$.  For exactness, suppose
$w<_{J_\theta}v$.  Outside a $J_\theta$-small set, for each
$\rho\in\gb_\theta$ there is an $i(\rho)<\kappa$ with
$w(\rho)<v_{i(\rho)}(\rho)$.  Since
$|\gb_\theta|<\kappa=\cf(\kappa)$, one $i<\kappa$ works
simultaneously outside a $J_\theta$-small set.  Hence
$w<_{J_\theta}v_i=_{J_\theta}f^\theta_{\alpha_i}$.
By Lemma~\ref{1.7}(c), $f^\theta_\delta$ is also an exact upper bound,
and therefore Lemma~\ref{j0.25} gives
$v=_{J_\theta}f^\theta_\delta$.
\end{proof}

We now state and prove the main result of this section.

\begin{theorem}
\label{1.8}
Assume Hypotheses~\ref{1.6} and \ref{1.61}.
Then the following  hold.
\begin{enumerate}
\item[$(\alpha)$]
$
D^1_{\ga,\kappa}=D^2_{\ga,\kappa}.
$

\item[$(\beta)$]
\begin{enumerate}
\item[$(i)$] There is an $(\ga,\kappa)$-club$^1$ of cardinality
$\lambda_\ga=\max\pcf(\ga)$.

\item[$(ii)$] Every $(\ga,\kappa)$-club$^2$ has cardinality at least
$\lambda_\ga$.
\end{enumerate}

\item[$(\gamma)$] There is a family
$
\bar\cF^*=\langle\cF^*_\theta:
\theta\in\pcf(\ga)\backslash\{\lambda_\ga\}\rangle
$
such that, for every
$\theta\in\pcf(\ga)\backslash\{\lambda_\ga\}$:
\begin{enumerate}
\item[$(a)$] $\cF^*_\theta$ is a
$(\gb_\theta,\kappa)$-club$^1$ of cardinality $\theta$; moreover,
for every $g\in\Pi\gb_\theta$,
$
\left|\{f\in\cF^*_\theta:
f<_ {J_{<\theta}[\gb_\theta]}g\}\right|<\theta.
$

\item[$(b)$] If $\sigma\in\gb_\theta$ and
$f\in\cF^*_\theta$, then
$
f\rest\gb_\sigma\in\cF^*_\sigma.
$

\item[$(c)$] If
$\gc\in J^+_{<\theta}[\gb_\theta]$, $f_1,f_2\in\cF^*_\theta$, and
$
f_1\rest\gc\leq_{J_{<\theta}[\gb_\theta]}
f_2\rest\gc,
$
then
$
f_1\leq_{J_{<\theta}[\gb_\theta]}f_2.
$
\end{enumerate}

\item[$(\delta)$] Let
$\bar f=\langle f_\alpha:\alpha<\lambda_\ga\rangle$ satisfy $\circledast^{\ga}_{\bar f}$ and
$f_\alpha(\lambda_\ga)=\alpha$.  Define
$
\cF^*_{\lambda_\ga}=\{f\in\Pi\ga:
\text{ for some }\delta\in\flat_\kappa(\bar f),\
f=_{J_{<\lambda_\ga}[\ga]}f_\delta,
\text{ and }f\rest\gb_\theta\in\cF^*_\theta
\text{ for every }\theta<\lambda_\ga\text{ in }\pcf(\ga)\}.
$
Then $\cF^*_{\lambda_\ga}$ is an
$(\ga,\kappa)$-club$^1$, and the enlarged family
$\langle\cF^*_\theta:\theta\in\pcf(\ga)\rangle$ satisfies
clause $(\gamma)$ also at $\theta=\lambda_\ga$.

\item[$(\varepsilon)$] With $\bar f$ as in clause $(\delta)$, let
$\cF_*$ be an
$(\ga,\kappa)$-club$^2$ and let $C\subseteq\lambda_\ga$ be club.
For $\delta\in C\cap\flat_\kappa(\bar f)$, set
$
\cG^1_\delta[\bar f,\cF_*,\bar\cF^*]=\{f\in\cF_*:
f=_{J_{<\lambda_\ga}[\ga]}f_\delta,
f\rest\gb_\theta\in\cF^*_\theta
\text{ for every }\theta<\lambda_\ga\text{ in }\pcf(\ga)\}.
$
Then
$
\cH=\bigcup_{\delta\in C\cap\flat_\kappa(\bar f)}
\cG^1_\delta[\bar f,\cF_*,\bar\cF^*]
$
is cofinal in $\Pi\ga$ and contains an
$(\ga,\kappa)$-club$^1$.  In particular, every club$^2$ contains a
club$^1$.
\end{enumerate}
\end{theorem}
\begin{PROOF}{\ref{1.8}}
Set
$
J_\theta=J_{<\theta}[\gb_\theta]
$
and
$
\lambda=\lambda_\ga.
$
For every $\theta\in\pcf(\ga)$, apply Lemma~\ref{1.7} to the
pcf-closed generator $\gb_\theta$.  At the top coordinate
$\theta=\lambda$, take $\bar f^\lambda$ to be the scale $\bar f$
appearing in items $(\delta)$ and $(\varepsilon)$.  Thus we can fix
scales satisfying
$\circledast^{\gb_\theta}_{\bar f^\theta}$ and the normalization
\[
\max\gb_\theta=\theta,
\qquad
f^\theta_\alpha(\theta)=\alpha
\quad(\alpha<\theta).
\tag{2.1}
\]

\medskip
\noindent
\emph{Proof of clause $(\gamma)$:}
We construct $\cF^*_\theta$ by induction on
$\theta\in\pcf(\ga)\backslash\{\lambda\}$. By the smoothness,
every $\sigma\in\gb_\theta\backslash\{\theta\}$ is below $\theta$,
so by the induction hypothesis, we may assume that the families $\cF^*_\sigma$ are constructed.
Set
\[
\cF^0_\theta=
\{f\in\Pi\gb_\theta:
(\exists\delta\in\flat_\kappa(\bar f^\theta))\
f=_{J_\theta}f^\theta_\delta\}.
\]
By Lemma \ref{A preliminary good-representative lemma} applied to $E=\theta$, the set
$\cF^0_\theta$ is cofinal.  Define
\[
\cF^*_\theta=
\{f\in\cF^0_\theta:
(\forall\sigma\in\gb_\theta\backslash\{\theta\})\
f\rest\gb_\sigma\in\cF^*_\sigma\}.
\tag{2.2}
\]

We first prove that $\cF^*_\theta$ is cofinal.  Fix
$u\in\Pi\gb_\theta$.  Recursively choose, for $i<\kappa$,
functions $x_i,r_i$, ordinals $\delta_i$, and functions
$s_{i,\sigma}$ for
$\sigma\in\gb_\theta\backslash\{\theta\}$ so that
the following conditions are satisfied:
\begin{itemize}
\item $u<^2x_i<^2r_i<^2x_{i+1},$
\item $r_i=_{J_\theta}f^\theta_{\delta_i},$

\item $\delta_i\in\flat_\kappa(\bar f^\theta),$

\item $\sup_{j<i}\delta_j<\delta_i,$

\item $s_{i,\sigma}\in\cF^*_\sigma,$

\item $x_i\rest\gb_\sigma<^2s_{i,\sigma}
<^2x_{i+1}\rest\gb_\sigma.$
\end{itemize}
At stage $i$, find $r_i$ using Lemma \ref{A preliminary good-representative lemma}, and obtain each
$s_{i,\sigma}$ from the inductive cofinality of $\cF^*_\sigma$.
There are fewer than $\kappa$ such $\sigma$'s, so a point-wise strict
upper bound $x_{i+1}\in\Pi\gb_\theta$ exists. At limit stages take
$x_i$ point-wise strictly above the preceding $x_j$'s.

Let $x=\lim_{i<\kappa}x_i$.  For every
$\sigma\in\gb_\theta\backslash\{\theta\}$,
$\langle s_{i,\sigma}:i<\kappa\rangle$ is point-wise increasing and
has limit $x\rest\gb_\sigma$.  By the induction hypothesis,
\[
x\rest\gb_\sigma\in\cF^*_\sigma.
\tag{2.3}
\]
For each $i$, choose a finite $\Theta_i\subseteq\gb_\theta\cap\theta$ such that
$r_i=f^\theta_{\delta_i}$ outside $\gb_{\Theta_i}$.  After passing to
an unbounded subset of $\kappa$, all the $\Theta_i$ are equal.
As in the proof of Lemma \ref{A preliminary good-representative lemma},
 for $\delta=\sup_{i<\kappa}\delta_i$,
\[
\delta\in\flat_\kappa(\bar f^\theta)
\quad\text{and}\quad
x=_{J_\theta}f^\theta_\delta.
\tag{2.4}
\]
Equations (2.3) and (2.4) give $x\in\cF^*_\theta$, and $u<^2x$.

Next we prove $\kappa$-closure under $<^1$.  Let
$\langle h_i:i<\kappa\rangle$ be point-wise non-decreasing in
$\cF^*_\theta$, and set $h=\lim_{i<\kappa}h_i$.  For each $i$ choose
$\delta_i\in\flat_\kappa(\bar f^\theta)$ such that
$h_i=_{J_\theta}f^\theta_{\delta_i}$. Such a $\delta_i$ is unique by
normalization (2.1), since $h_i(\theta)=\delta_i$.  The sequence
$\langle\delta_i:i<\kappa\rangle$ is non-decreasing.  Passing to a
cofinal subsequence, it is either constant or strictly increasing.
By further refining the sequence, we may fix a finite
$\Theta\subseteq\gb_\theta\cap\theta$ such that
\[
h_i=f^\theta_{\delta_i}
\quad\text{on }\gb_\theta\backslash\gb_\Theta
\tag{2.5}
\]
for every $i$ in the subsequence.
If the $\delta_i$ are constant with value $\delta$, then
$h=_{J_\theta}f^\theta_\delta$.  If they are strictly increasing, put
$\delta=\sup_{i<\kappa}\delta_i$. Equation (2.5) gives a witness for
$(\bar f^\theta,\delta)$. As in the proof of
Lemma~\ref{A preliminary good-representative lemma}, $h$ is an exact
upper bound of $\bar f^\theta\rest\delta$, so
$\delta\in\flat_\kappa(\bar f^\theta)$. By Lemma~\ref{1.7}(c) and
Lemma~\ref{j0.25},
$h=_{J_\theta}f^\theta_\delta$.  In both cases, for each
$\sigma<\theta$ in $\gb_\theta$, the induction hypothesis gives
$
h\rest\gb_\sigma=
\lim_{i<\kappa}(h_i\rest\gb_\sigma)\in\cF^*_\sigma.
$
Thus $h\in\cF^*_\theta$.

We now compute the cardinality.  For each $f\in\cF^*_\theta$, choose
$\delta(f)<\theta$ and a finite
$\Theta(f)\subseteq\gb_\theta\cap\theta$ so that
\[
f=f^\theta_{\delta(f)}
\quad\text{on }\gb_\theta\backslash\gb_{\Theta(f)}.
\tag{2.6}
\]
For fixed $\delta$ and $\Theta$, a function in the corresponding
fiber is determined by the finite tuple
$\langle f\rest\gb_\sigma:\sigma\in\Theta\rangle$.  Hence that fiber
has cardinality at most
$
\prod_{\sigma\in\Theta}|\cF^*_\sigma|<\theta.
$
There are only $\theta$ possible pairs $(\delta,\Theta)$, so
$|\cF^*_\theta|\leq\theta$.  Cofinality and
$\cf(\Pi\gb_\theta)=\max\pcf(\gb_\theta)=\theta$ give the reverse
inequality.  Thus $|\cF^*_\theta|=\theta$.

Now suppose
$g\in\Pi\gb_\theta$, and choose $\alpha<\theta$ with
$g<_{J_\theta}f^\theta_\alpha$.  If
$f\in\cF^*_\theta$ and $f<_{J_\theta}g$, then necessarily
$\delta(f)<\alpha$.  There are fewer than $\theta$ possible
$\delta(f)$, and every fiber in (2.6) has cardinality less than
$\theta$; regularity of $\theta$ yields
$
|\{f\in\cF^*_\theta:f<_{J_\theta}g\}|<\theta.
$

Clause $(\gamma)(b)$ is part of definition (2.2).  For clause
$(\gamma)(c)$, let $\gc\in J^+_\theta$ and suppose
$f_1\rest\gc\leq_{J_\theta}f_2\rest\gc$.  Write
$f_m=_{J_\theta}f^\theta_{\delta_m}$ for $m=1,2$.  If
$\delta_2<\delta_1$, then
$f^\theta_{\delta_2}<_{J_\theta}f^\theta_{\delta_1}$, which contradicts our assumption.
Therefore $\delta_1\leq\delta_2$, and hence
$f_1\leq_{J_\theta}f_2$.  This completes the induction and proves
clause $(\gamma)$.

\medskip
\noindent
\emph{Proof of clause $(\delta)$:}
 Apply the same construction as above
with $\theta=\lambda$, $\gb_\lambda=\ga$, and
$J_\lambda=J_{<\lambda}[\ga]$.  The set defined in clause $(\delta)$
is exactly the analogue of (2.2).
 Also by the same argument as above,
$\cF^*_\lambda$ is cofinal.

For closure, let $\langle h_i:i<\kappa\rangle$ be point-wise
non-decreasing in $\cF^*_\lambda$.  The representing ordinals are
$\delta_i=h_i(\lambda)$, so they form a non-decreasing sequence. By going to a subsequence as before,
we can assume that for some finite $\Theta\subseteq\ga\cap\lambda$,
$
h_i=f^\lambda_{\delta_i}$ on
$\ga\backslash\gb_\Theta,$ and $\langle\delta_i:i<\kappa\rangle$
is either constant or strictly increasing. Set
$\delta=\sup_{i<\kappa}\delta_i$.
In the second case the point-wise sequence outside the fixed generator
witnesses $\delta\in\flat_\kappa(\bar f)$, and its limit is an exact
upper bound of $\bar f\rest\delta$.  In both cases the limit is
$=_{J_\lambda}f_\delta$, and its restriction to every lower
$\gb_\theta$ belongs to $\cF^*_\theta$ by closure of the latter.
Thus $\cF^*_\lambda$ is a club$^1$.
The cardinality computations are as before.  This proves clause $(\delta)$.

\medskip
\noindent
\emph{Proof of clause $(\varepsilon)$:}
We first show that $\cH$ is cofinal. Fix
$u\in\Pi\ga$.  Construct by induction on $i<\kappa$ functions
$x_i,r_i,q_i$, ordinals $\alpha_i\in C$, finite sets
$\Theta_i\subseteq\ga\cap\lambda$, and
functions $s_{i,\theta}\in\cF^*_\theta$ for every
$\theta<\lambda$ in $\pcf(\ga)$, so that
\begin{itemize}
\item $u<^2x_i<^2r_i<^2q_i<^2x_{i+1},$
\item $x_i<_{J_\lambda}f_{\alpha_i},$

\item $\sup_{j<i}\alpha_j<\alpha_i,$
\item $r_i=_{J_\lambda}f_{\alpha_i},$

\item $r_i=f_{\alpha_i}$ on $\ga\backslash\gb_{\Theta_i},$
\item $q_i\in\cF_*,$
\item $q_i\rest\gb_\theta<^2s_{i,\theta}
<^2x_{i+1}\rest\gb_\theta.$
\end{itemize}

At limit stages take $x_i$ point-wise strictly above the preceding
$x_j$'s.

Let $q=\lim_{i<\kappa}q_i$ and
$\delta=\sup_{i<\kappa}\alpha_i$.  The sequence
$\langle q_i:i<\kappa\rangle$ is pointwise strictly increasing, so
$q\in\cF_*$ by club$^2$ closure.  After thinning, the $\Theta_i$ are
constant. The exact-upper-bound argument in the proof of
Lemma~\ref{A preliminary good-representative lemma} gives
$
\delta\in C\cap\flat_\kappa(\bar f)$
and
$q=_{J_\lambda}f_\delta.$
Moreover,
$
q\rest\gb_\theta=\lim_{i<\kappa}s_{i,\theta}\in\cF^*_\theta
$
for every lower $\theta$.  Hence $q\in\cH$ and $u<^2q$.

We now extract a club$^1$ from $\cH$.  For $h\in\cH$, let
$\delta(h)=h(\lambda)$. By repeating the preceding fusion above $h$ and
taking $\alpha_0>\delta(h)$, we get a choice function
$
R:\cH\longrightarrow\cH
$
such that
\[
h<^2R(h)
\quad\text{and}\quad
\delta(h)<\delta(R(h)).
\tag{2.7}
\]
Let $\cK$ be the set of all limits
$
k=\lim_{i<\kappa}h_i
$
where $h_i\in\cH$ and
\[
R(h_i)<^2h_j\qquad(i<j<\kappa).
\tag{2.8}
\]
The set $\cK$ is cofinal.  Indeed, given $u\in\Pi\ga$, choose
$h_0\in\cH$ above $u$.  Having chosen
$\langle h_j:j<i\rangle$, take a point-wise upper bound of
$\{R(h_j):j<i\}$ and then use the cofinality of $\cH$ to choose
$h_i\in\cH$ strictly above that upper bound.
Its limit belongs to $\cK$ and lies strictly above $u$.
If $k\in\cK$ is witnessed by $\langle h_i:i<\kappa\rangle$, then
$k\in\cF_*\cap\cF^*_\lambda$ by closure, and $k(\lambda)\in C$ since
$h_i(\lambda)\in C$ for every $i<\kappa$. Thus
$\cK\subseteq\cH\subseteq\cF_*$.

Finally, $\cK$ is closed under point-wise non-decreasing
$\kappa$-sequences.  Suppose
$\langle k_i:i<\kappa\rangle$ is such a sequence, and for each $i$ fix
a witness $\langle h^i_j:j<\kappa\rangle$ as in (2.8).  We recursively
choose $j_i<\kappa$ so that
$
y_i:=h^i_{j_i}
$
is point-wise strictly above all $R(y_m)$ for $m<i$ and all $h^m_n$
for $m,n<i$. All these functions are point-wise strictly below $k_i$:
they are strictly below the corresponding $k_m$ by (2.8), and
$k_m<^1 k_i$. Since there are fewer than $\kappa$ functions and
$|\ga|<\kappa$, one index $j_i$ suffices.
 Then
$R(y_m)<^2y_i$ for $m<i$, and
$
\lim_{i<\kappa}y_i=\lim_{i<\kappa}k_i.
$
Thus $\langle y_i:i<\kappa\rangle$ witnesses that the latter limit is
in $\cK$.  Therefore $\cK$ is an $(\ga,\kappa)$-club$^1$, proving
clause $(\varepsilon)$.

\medskip
\noindent
\emph{Proof of items $(\alpha)$ and $(\beta)$:}
Observation~\ref{1.5}(1) gives
$D^1_{\ga,\kappa}\subseteq D^2_{\ga,\kappa}$.  Conversely, if
$X\in D^2_{\ga,\kappa}$, choose a club$^2$
$\cF_*\subseteq X$.  Clause $(\varepsilon)$ supplies a club$^1$
$\cK\subseteq\cF_*\subseteq X$.  Hence
$X\in D^1_{\ga,\kappa}$, proving $(\alpha)$.

Clause $(\delta)$ gives a club$^1$ of cardinality $\lambda$, proving
$(\beta)(i)$.  If $\cF$ is any club$^2$, then it is cofinal in
$\Pi\ga$, so
\[
|\cF|\geq\cf(\Pi\ga)=\max\pcf(\ga)=\lambda
\]
by the pcf theorem.  This proves $(\beta)(ii)$ and completes the proof.
\end{PROOF}

By Theorem~\ref{1.8}$(\alpha)$, the two filters agree.  From now on
we write
\[
D_{\ga,\kappa}:=D^1_{\ga,\kappa}=D^2_{\ga,\kappa}
\]
and use \emph{stationary} without a superscript for positivity with
respect to this common filter.

\begin{conclusion}
\label{1.13}
Assume Hypotheses~\ref{1.6} and \ref{1.61}.  For each
$\theta\in\ga$, let
$
\bar f^\theta=\langle f^\theta_\alpha:\alpha<\theta\rangle
$
be a normalized scale satisfying
$\circledast^{\gb_\theta}_{\bar f^\theta}$, so that
$f^\theta_\alpha(\theta)=\alpha$.  Define, by induction on
$\theta\in\ga$,
\[
\begin{split}
\cF_\theta=\{f\in\Pi\gb_\theta:
&\text{for some }\delta\in\flat_\kappa(\bar f^\theta),\quad
f=_{J_{<\theta}[\gb_\theta]}f^\theta_\delta,\\
&f\rest\gb_\sigma\in\cF_\sigma
\text{ for every }\sigma\in\gb_\theta\cap\theta\}.
\end{split}
\tag{2.9}
\]
Then $\cF_\theta$ is a $(\gb_\theta,\kappa)$-club$^1$ of
cardinality $\theta$.  Moreover,
$\langle\cF_\theta:\theta\in\ga\rangle$ satisfies
Theorem~\ref{1.8}$(\gamma)(a)$--$(c)$.
\end{conclusion}
\begin{remark}
\label{a21}
The recursion in (2.9) has a finite tree representation.  At a node
labelled by $\theta$, a member of $\cF_\theta$ agrees modulo
$J_{<\theta}[\gb_\theta]$ with some
$f^\theta_\delta$, where
$\delta\in\flat_\kappa(\bar f^\theta)$; i.e.,
\[
f\rest\gb_\theta
=_{J_{<\theta}[\gb_\theta]}f^\theta_\delta.
\tag{2.10}
\]
Its disagreement set is
covered by finitely many generators $\gb_\sigma$ with $\sigma<\theta$.
The resulting rooted tree is finitely branching, and its labels
strictly decrease along every branch.  It has no infinite branch by
the well-foundedness of the ordinals, and hence is finite by K\"onig's
lemma.  Thus every member of $\cF_{\lambda_\ga}$ is determined from
finitely many scale pieces.  Conversely, any finitely many scale pieces
 that satisfiy the restriction requirements in (2.9)
defines a member of $\cF_{\lambda_\ga}$.
\end{remark}

\begin{definition}
\label{a24}
Assume Hypotheses~\ref{1.6} and \ref{1.61}.
\begin{enumerate}
\item A  \emph{pcf-system} is a tuple
$
\mathbf f=\langle\ga,\bar\gb,
\langle\bar f^\theta:\theta\in\ga\rangle\rangle
$
satisfying the following conditions:
\begin{enumerate}
\item[$(a)$] $\bar\gb=\langle\gb_\theta:\theta\in\ga\rangle$ is
the fixed smooth closed generating sequence, with
$\gb_{\lambda_\ga}=\ga$ and $\max\gb_\theta=\theta$.

\item[$(b)$] For each $\theta\in\ga$,
$
\bar f^\theta=\langle f^\theta_\alpha:\alpha<\theta\rangle
$
is $<_{J_{<\theta}[\gb_\theta]}$-increasing and cofinal in
$\Pi\gb_\theta$, and 
$f^\theta_\alpha(\theta)=\alpha$.

\item[$(c)$] If $\delta<\theta$,
$|\ga|<\cf(\delta)<\min(\ga)$, and
$\bar f^\theta\rest\delta$ has an e.u.b. modulo
$J_{<\theta}[\gb_\theta]$, then $f^\theta_\delta$ is such an e.u.b.
\end{enumerate}

\item For a pcf-system $\mathbf f$, define
$\cF_{\mathbf f,\kappa,\theta}\subseteq\Pi\gb_\theta$ recursively by
\[
\begin{split}
\cF_{\mathbf f,\kappa,\theta}=\{g\in\Pi\gb_\theta:
&\text{for some }\delta\in\flat_\kappa(\bar f^\theta),\quad
g=_{J_{<\theta}[\gb_\theta]}f^\theta_\delta,\\
&g\rest\gb_\sigma\in\cF_{\mathbf f,\kappa,\sigma}
\text{ for every }\sigma\in\gb_\theta\cap\theta\}.
\end{split}
\tag{2.11}
\]
Finally, set
$
\cF_{\mathbf f,\kappa}:=
\cF_{\mathbf f,\kappa,\lambda_\ga}.
$
\end{enumerate}
\end{definition}
\begin{theorem}
\label{a27}
Assume Hypotheses~\ref{1.6} and \ref{1.61}.
\begin{enumerate}
\item There is a pcf-system $\mathbf f$ based on
$(\ga,\bar\gb)$.

\item For every such pcf-system,
$\cF_{\mathbf f,\kappa}$ is an $(\ga,\kappa)$-club$^1$ of
cardinality $\lambda_\ga$.
\end{enumerate}
\end{theorem}

\begin{proof}
\emph{$(1)$:}
For each $\theta\in\ga$, by the closedness of the generating sequence,
$
\pcf(\gb_\theta)=\gb_\theta,
$
and
$
\max\gb_\theta=\theta.$
By applying Lemma~\ref{1.7} to $\gb_\theta$, we get  a normalized
$<_{J_{<\theta}[\gb_\theta]}$-increasing cofinal scale
$\bar f^\theta$ for which every initial segment having an exact upper
bound is represented by its indexed member.
Then
$
\mathbf f=\langle\ga,\bar\gb,
\langle\bar f^\theta:\theta\in\ga\rangle\rangle
$
is required pcf-system.

\medskip
\noindent
\emph{$(2)$:}
We prove by induction on $\theta\in\ga$ that
$
\cF_\theta:=\cF_{\mathbf f,\kappa,\theta}
$
is a $(\gb_\theta,\kappa)$-club$^1$ of cardinality $\theta$.
Set $J_\theta=J_{<\theta}[\gb_\theta]$.
Given $u\in\Pi\gb_\theta$ and $\eta<\theta$, we show that there are
$
\delta\in\flat_\kappa(\bar f^\theta)
$
and
$
v\in\Pi\gb_\theta
$
such that $\eta<\delta$, $u<^2v$, and
$v=_{J_\theta}f^\theta_\delta$.  To see this, recursively choose
$
\langle x_i,\alpha_i,v_i,\Theta_i:i<\kappa\rangle
$
so that $x_0>^2u$, the ordinals $\alpha_i$ are strictly increasing
above $\eta$,
$x_i<_{J_\theta}f^\theta_{\alpha_i}$,
$\Theta_i\subseteq\gb_\theta\cap\theta$ is finite, and
\[
\{\rho\in\gb_\theta:
x_i(\rho)\geq f^\theta_{\alpha_i}(\rho)\}
\subseteq\gb_{\Theta_i}.
\tag{2.12}
\]
Define $v_i$ to equal $f^\theta_{\alpha_i}$ outside
$\gb_{\Theta_i}$ and set
\[
v_i(\rho)=
\max\{f^\theta_{\alpha_i}(\rho),x_i(\rho)+1\}
\quad(\rho\in\gb_{\Theta_i}).
\]
Choose $x_{i+1}>^2v_i$; at limit stages take a strict pointwise upper
bound of the preceding $v_j$'s.
Since $|[\ga]^{<\omega}|< \kappa$, on an
unbounded set $I\subseteq\kappa$, the value of $\Theta_i$ is a fixed
finite set $\Theta$.  Set
$
\delta=\sup_{i<\kappa}\alpha_i
$
and
$
v=\lim_{i<\kappa}v_i.
$
On $\gb_\theta\backslash\gb_\Theta$, the sequence
$\langle f^\theta_{\alpha_i}:i\in I\rangle$ is point-wise increasing,
so it witnesses that $\delta$ is a good point of cofinality $\kappa$.
The function $v$ is an exact upper bound of $\bar f^\theta\rest\delta$
by the argument in the proof of Lemma~\ref{A preliminary good-representative lemma}.
Thus by Definition~\ref{a24}(1)(c) and Lemma~\ref{j0.25},
$v=_{J_\theta}f^\theta_\delta$.

We next prove cofinality of $\cF_\theta$. The proof is similar to the previous arguments. Fix
$u\in\Pi\gb_\theta$.  For $i<\kappa$, we recursively choose
$x_i,r_i\in\Pi\gb_\theta$, an ordinal
$\delta_i\in\flat_\kappa(\bar f^\theta)$, and, for every
$\sigma\in\gb_\theta\cap\theta$, a function
$s_{i,\sigma}\in\cF_\sigma$, so that
\begin{itemize}
\item $u<^2x_i<^2r_i<^2x_{i+1},$
\item $r_i=_{J_\theta}f^\theta_{\delta_i},$
\item $\sup_{j<i}\delta_j<\delta_i,$
\item $x_i\rest\gb_\sigma<^2s_{i,\sigma}
<^2x_{i+1}\rest\gb_\sigma.$
\end{itemize}
At limit stages take $x_i$ point-wise strictly above the preceding
$x_j$'s.
Let $x=\lim_{i<\kappa}x_i$.  For each  $\sigma$,
$\langle s_{i,\sigma}:i<\kappa\rangle$ is pointwise increasing with
limit $x\rest\gb_\sigma$; the induction hypothesis therefore gives
\[
x\rest\gb_\sigma\in\cF_\sigma.
\tag{2.13}
\]
For every $i$, fix a finite $\Theta_i\subseteq\gb_\theta\cap\theta$ such that
$r_i=f^\theta_{\delta_i}$ outside $\gb_{\Theta_i}$.  After restricting to
an unbounded subset of $\kappa$, all $\Theta_i$ are equal.
Thus as before,
if $\delta=\sup_{i<\kappa}\delta_i$, then we have
\[
\delta\in\flat_\kappa(\bar f^\theta)
\quad\text{and}\quad
x=_{J_\theta}f^\theta_\delta.
\tag{2.14}
\]
Equations (2.13) and (2.14) imply $x\in\cF_\theta$, while
$u<^2x$.  Thus $\cF_\theta$ is cofinal.

We next prove closure.  Let
$\langle h_i:i<\kappa\rangle$ be point-wise non-decreasing in
$\cF_\theta$, and let $h=\lim_{i<\kappa}h_i$. Since $\{\theta\}$ is
$J_\theta$-positive and $h_i(\theta)=\delta_i$,   there is a unique
$\delta_i\in\flat_\kappa(\bar f^\theta)$ such that
$h_i=_{J_\theta}f^\theta_{\delta_i}$.  The sequence $\langle\delta_i:i<\kappa\rangle$
is non-decreasing,  by passing to  a cofinal subset of $\kappa$,   it is either
constant or strictly increasing, and we may further assume that for a
fixed finite $\Theta\subseteq\gb_\theta\cap\theta$,
\[
h_i=f^\theta_{\delta_i}
\quad\text{on }\gb_\theta\backslash\gb_\Theta.
\tag{2.15}
\]

If all $\delta_i$ are equal to $\delta$, then
$h=_{J_\theta}f^\theta_\delta$.  Otherwise set
$\delta=\sup_{i<\kappa}\delta_i$, so $\cf(\delta)=\kappa$.
Equation (2.15) witnesses
$\delta\in\flat_\kappa(\bar f^\theta)$, and  that $h$ is an exact upper bound of
$\bar f^\theta\rest\delta$. Thus by Definition~\ref{a24}(1)(c) and
Lemma~\ref{j0.25}, we have $h=_{J_\theta}f^\theta_\delta$.
In either case, for every $\sigma\in\gb_\theta\cap\theta$,
by the induction hypothesis
$
h\rest\gb_\sigma
=\lim_{i<\kappa}(h_i\rest\gb_\sigma)\in\cF_\sigma.
$
Hence $h\in\cF_\theta$, proving $\kappa$-closure under $<^1$.

It remains to compute the cardinality.  For each $f\in\cF_\theta$,
choose $\delta(f)<\theta$ and a finite
$\Theta(f)\subseteq\gb_\theta\cap\theta$ so that
\[
f=f^\theta_{\delta(f)}
\quad\text{on }\gb_\theta\backslash\gb_{\Theta(f)}.
\tag{2.16}
\]
For fixed $\delta$ and $\Theta$, a function in the corresponding fiber
is determined by
$
\langle f\rest\gb_\sigma:\sigma\in\Theta\rangle.
$
By the induction hypothesis, the number of possible tuples is at most
$
\prod_{\sigma\in\Theta}|\cF_\sigma|
=\prod_{\sigma\in\Theta}\sigma<\theta.
$
There are only $\theta$ possible pairs $(\delta,\Theta)$, and therefore
$|\cF_\theta|\leq\theta$.  On the other hand, $\cF_\theta$ is
pointwise cofinal in $\Pi\gb_\theta$, whose cofinality is
$\max\pcf(\gb_\theta)=\theta$.  Thus
$|\cF_\theta|=\theta$.

This completes the induction.  At
$\theta=\lambda_\ga$ we have $\gb_\theta=\ga$ and
$\cF_\theta=\cF_{\mathbf f,\kappa}$, so this family is an
$(\ga,\kappa)$-club$^1$ of cardinality $\lambda_\ga$, as required.
\end{proof}

\begin{discussion}
\label{a29}
It is natural to ask whether the club filter is preserved by projection
to a tail of the product:
\[
\cF\in D^1_{\ga,\kappa},\quad\theta\in\ga
\quad\Longrightarrow\quad
\cF\rest(\ga\backslash\theta)\in
D^1_{\ga\backslash\theta,\kappa}.
\tag{2.17}
\]
The following gives an obstruction to (2.17).  Suppose
$\lambda=\lambda_\ga$, and let
$\bar f=\langle f_\alpha:\alpha<\lambda\rangle$ be a  scale satisfying $\circledast^{\ga}_{\bar f}$, as in Lemma~\ref{1.7},
and suppose that its set of bad points of cofinality $\kappa$,
$
B_\kappa(\bar f):=
S^\lambda_\kappa\backslash\flat_\kappa(\bar f),
$
is stationary, see  \cite{Sh:1008}.  Consider the set
\[
\cF^0=\{g\in\Pi\ga:
(\exists\delta\in\flat_\kappa(\bar f))\
g=_{J_{<\lambda}[\ga]}f_\delta\}.
\tag{2.18}
\]
Then $\cF^0$ is an $(\ga,\kappa)$-club$^1$.
Since $\{\lambda\}$ is
$J_{<\lambda}[\ga]$-positive and $f_\delta(\lambda)=\delta$, projection
to the last coordinate gives, after identifying
$\Pi\{\lambda\}$ with $\lambda$,
\[
\cF^0\rest\{\lambda\}=\flat_\kappa(\bar f).
\tag{2.19}
\]
The right-hand side is disjoint from
$B_\kappa(\bar f)$ and therefore cannot contain a
$(\{\lambda\},\kappa)$-club.
 Thus (2.19) is not in $D^1_{\{\lambda\},\kappa}$, so
(2.17) fails whenever the indicated stationary bad scale exists.
\end{discussion}

\section{Reasonable clubs}

\begin{definition}
\label{1n.11}
Assume Hypotheses~\ref{1.6} and \ref{1.61}, and let
$\ell\in\{1,2\}$.  For every non-empty $\gc\subseteq\ga$, set
$
\lambda_{\gc}=\max\pcf(\gc)
$
and
$
J_{\gc}=J_{<\lambda_{\gc}}[\gc].
$
We call $\cF\subseteq\Pi\ga$ a
\emph{reasonable $(\ga,\kappa)$-club$^\ell$} if the following
conditions hold.
\begin{enumerate}
\item[$(a)$] $\cF$ is a $(\ga,\kappa)$-club$^\ell$.

\item[$(b)$] For every nonempty $\gc\subseteq\ga$ and
$f_1,f_2\in\cF$, exactly one of the following holds:
\begin{enumerate}
\item[$(\alpha)$]
$f_1\rest\gc<_{J_{\gc}}f_2\rest\gc$;
\item[$(\beta)$]
$f_1\rest\gc=_{J_{\gc}}f_2\rest\gc$;
\item[$(\gamma)$]
$f_2\rest\gc<_{J_{\gc}}f_1\rest\gc$.
\end{enumerate}
\item[$(c)$] For every nonempty $\gc\subseteq\ga$, the quotient
$
\{f\rest\gc:f\in\cF\}/={}_{J_{\gc}}
$
is well-ordered under $<_{J_{\gc}}$.\footnote{By clause $(b)$, it  suffices to say the quotient is  well-founded under $<_{J_{\gc}}$.}  For $f\in\cF$, let $\alpha_{\cF,\gc}(f)$ denote its rank in this
well-order
\[
\alpha_{\cF,\gc}(f)=
\sup\{\alpha_{\cF,\gc}(g)+1:
g\in\cF\text{ and }g\rest\gc<_{J_{\gc}}f\rest\gc\},
\]
and require $\alpha_{\cF,\gc}(f)<\lambda_{\gc}$.
For $\theta\in\ga$,  set
$
\alpha_{\cF,\theta}(f)=
\alpha_{\cF,\gb_\theta}(f).
$

\item[$(d)$] For $\theta\in\ga$, define
$
\alpha'_{\cF,\theta}(f)=f(\theta)\qquad(f\in\cF).
$
The coordinate $f(\theta)$ and the quotient order on
$\Pi\gb_\theta/J_{<\theta}[\gb_\theta]$ are coherent in the following
sense:
\begin{enumerate}
\item[$(\alpha)$] If $f_1(\theta)<f_2(\theta)$, then
$
f_1\rest\gb_\theta
<_{J_{<\theta}[\gb_\theta]}
f_2\rest\gb_\theta.
$
\item[$(\beta)$] If $f_1(\theta)=f_2(\theta)$, then
$
f_1\rest\gb_\theta
=_{J_{<\theta}[\gb_\theta]}
f_2\rest\gb_\theta.
$
\end{enumerate}
\item[$(e)$] For every nonempty $\gc\subseteq\ga$ and every
$g\in\Pi\gc$,
\[
\left|\{f\rest\gc:f\in\cF\text{ and }
f\rest\gc\leq_{J_{\gc}}g\}\right|<\lambda_{\gc}.
\]

\item[$(f)$] If $f_1,f_2\in\cF$, $\theta\in\ga$, and
$
f_1\rest(\ga\backslash\theta)
<^2 f_2\rest(\ga\backslash\theta),
$
then
$
f_1<_{J_{<\theta}[\ga]}f_2,
$
 equivalently, for some finite $\Theta\subseteq\ga\cap\theta$, if
$
\partial\in\ga\backslash\gb_\Theta
$, then
$
f_1(\partial)<f_2(\partial).
$
\end{enumerate}
\end{definition}
\begin{claim}
\label{1n.12}
Assume Hypotheses~\ref{1.6} and \ref{1.61}.
\begin{enumerate}
\item If $\cF\subseteq\Pi\ga$ is a reasonable
$(\ga,\kappa)$-club$^\ell$ and $\theta\in\ga$. Then
\[
E_\theta(\cF)=
\{f\in\cF:\alpha_{\cF,\theta}(f)=f(\theta)\}
\]
contains an $(\ga,\kappa)$-club$^1$. In particular,
$
B_\theta(\cF)=
\{f\in\cF:\alpha_{\cF,\theta}(f)\ne f(\theta)\}
$
is not $(\ga,\kappa)$-stationary.
\item If $\cF$ is a reasonable $(\ga,\kappa)$-club$^2$ and
$\emptyset\ne\gc\subseteq\ga$, then
$
|\cF\rest\gc|\leq\lambda_{\gc}.
$
Moreover, if $\ell\in\{1,2\}$ and
$\cF'\subseteq\cF$ is an $(\ga,\kappa)$-club$^\ell$, then $\cF'$ is a
reasonable $(\ga,\kappa)$-club$^\ell$.
\end{enumerate}
\end{claim}

\begin{PROOF}{\ref{1n.12}}
Fix $\theta\in\ga$, and write
$
J_\theta=J_{<\theta}[\gb_\theta],$
$
r(f)=\alpha_{\cF,\theta}(f),$
and
$s(f)=f(\theta).$
We first record four consequences of reasonableness.

\smallskip
\noindent
\emph{Rank domination.}
For every $f\in\cF$,
\[
r(f)\leq s(f).
\tag{3.1}
\]
Indeed, by Definition~\ref{1n.11}(d), if $g\rest\gb_\theta<_{J_\theta}f\rest\gb_\theta$, then
$g(\theta)<f(\theta)$.
 Consequently,
the map sending a predecessor class to its $\theta$-coordinate is an
order-preserving injection into $f(\theta)$, which proves (3.1).

\smallskip
\noindent
\emph{Cofinality of the ranks.}
The set $\{r(f):f\in\cF\}$ is cofinal in $\theta$:
\[
(\forall\beta<\theta)(\exists f\in\cF)\ r(f)>\beta.
\tag{3.2}
\]
To see this, note that $\cF\rest\gb_\theta$ is point-wise cofinal in
$\Pi\gb_\theta$, and hence its image is cofinal in
$\Pi\gb_\theta/J_\theta$.  By the pcf theorem,
$
\tcf(\Pi\gb_\theta/J_\theta)=\theta.
$
Now, if the ranks were bounded below $\theta$, then the well-ordered cofinal
suborder supplied by $\cF\rest\gb_\theta$ would have cofinality less
than $\theta$, a contradiction.

\smallskip
\noindent
\emph{Monotonicity.}
If $f,g\in\cF$ and
$f\rest\gb_\theta\leq g\rest\gb_\theta$ point-wise, then
\[
r(f)\leq r(g)
\quad\text{and}\quad
s(f)\leq s(g).
\tag{3.3}
\]
Similar result holds if $\leq$ is replaced by $<$.
  This follows directly from the quotient well-order and
from the definition of $s$.

\smallskip
\noindent
\emph{Continuity of the ranks.}
Suppose $\langle f_i:i<\kappa\rangle$ is point-wise strictly increasing
in $\cF$, and let
 $
f=\lim_{i<\kappa}f_i \in\cF.
 $
Then
\[
r(f)=\sup_{i<\kappa}r(f_i)
\quad\text{and}\quad
s(f)=\sup_{i<\kappa}s(f_i).
\tag{3.4}
\]
It suffices to prove the first equality. By  monotonicity
$\sup_{i<\kappa}r(f_i) \leq r(f)$.  Conversely,
let $g\in\cF$ satisfy
$g\rest\gb_\theta<_{J_\theta}f\rest\gb_\theta$.  Outside a member of
$J_\theta$, for every $\sigma\in\gb_\theta$ there is an
$i(\sigma)<\kappa$ such that
$
g(\sigma)<f_{i(\sigma)}(\sigma).
$
As $|\gb_\theta|<\kappa=\cf(\kappa)$, there is $i<\kappa$ such that
$
g(\sigma)<f_{i}(\sigma),
$
for all $\sigma\in\gb_\theta$ outside that member of $J_\theta$.
 Thus
$g\rest\gb_\theta<_{J_\theta}f_i\rest\gb_\theta$, so
$r(g)+1\leq r(f_i)$.

We now back to the proof of the claim.
We first prove clause $(1)$.  To show that
$E_\theta(\cF)$ is closed under point-wise strictly increasing
$\kappa$-sequences, let $\langle f_i: i< \kappa \rangle$ be a sequence from
$E_\theta(\cF)$ and set $f=\lim_{i<\kappa}f_i$. Then by (3.4),
\[
r(f)=\sup_{i<\kappa}r(f_i)
=\sup_{i<\kappa}s(f_i)=s(f),
\]
and hence $f \in E_\theta(\cF).$
To prove cofinality, let $h\in\Pi\ga$. We construct
$p_i,q_i\in\cF$ for $i<\kappa$ such that
\begin{itemize}
\item $h<^2p_i,$
and
$j<i$ $\Longrightarrow p_j<^2p_i\text{ and }q_j<^2p_i,
$
\item $s(p_i)<r(q_i).$
\end{itemize}
This is possible as $\kappa<\min(\ga)$ and $\cF$ is cofinal.
Set $p=\lim_{i<\kappa}p_i$.  Then $p\in\cF$ and $h<^2p$.  Also clearly
\[
r(p)
\leq s(p)
=\sup_{i<\kappa}s(p_i)
\leq\sup_{i<\kappa}r(q_i)
\leq\sup_{i<\kappa}r(p_{i+1})
=r(p).
\]
Thus $p\in E_\theta(\cF)$.  It follows that
$E_\theta(\cF)$ is an $(\ga,\kappa)$-club$^2$. By Theorem~\ref{1.8}$(\alpha)$,
$D^1_{\ga,\kappa}=D^2_{\ga,\kappa}$, so
$E_\theta(\cF)$ contains an $(\ga,\kappa)$-club$^1$.  Since it is
disjoint from $B_\theta(\cF)$, the latter is not stationary.

To prove clause $(2)$, fix a $<_{J_{\gc}}$-cofinal sequence
 $\langle h_\xi:\xi<\lambda_{\gc}\rangle $
in
 $\Pi\gc. $
For every $f\in\cF$, there is $\xi<\lambda_{\gc}$ such that
$f\rest\gc\leq_{J_{\gc}}h_\xi$.  Hence
\[
\cF\rest\gc=
\bigcup_{\xi<\lambda_{\gc}}
\{f\rest\gc:f\in\cF\text{ and }
f\rest\gc\leq_{J_{\gc}}h_\xi\}.
\]
By Definition~\ref{1n.11}(e), every set in the union has cardinality below $\lambda_{\gc}$, so $|\cF\rest\gc| \leq \lambda_{\gc}$.

Finally let $\cF'\subseteq\cF$ be an
$(\ga,\kappa)$-club$^\ell$. Items $(b)$, $(d)$, $(e)$, and $(f)$ of
Definition~\ref{1n.11} are inherited by subsets.  For clause $(c)$,
the quotient restriction order for $\cF'$ is clearly well-ordered.
Furthermore, $\alpha_{\cF',\gc}(f)
\leq\alpha_{\cF,\gc}(f)<\lambda_{\gc}$ for $f\in\cF'$.
Clause $(a)$ holds by the assumption on $\cF'$.  Therefore $\cF'$ is
a reasonable $(\ga,\kappa)$-club$^\ell$.
\end{PROOF}

We next collect the closure and lifting facts used below.

\begin{theorem}
\label{1n.14}
Assume Hypotheses~\ref{1.6} and \ref{1.61}.
\begin{enumerate}
\item For each $\ell\in\{1,2\}$ there is a reasonable
$(\ga,\kappa)$-club$^\ell$.

\item Let $\ga_1\subseteq\ga_2\subseteq\Reg$ satisfy
$
|\ga_2|<\kappa=\cf(\kappa)<\min(\ga_2).
$
If $\cF\subseteq\Pi\ga_2$ is an
$(\ga_2,\kappa)$-club$^\ell$ and $u\in\Pi\ga_1$, then the cone
\[
\cF[u]=
\{f\in\cF:u<^2f\rest\ga_1\}
\]
is an $(\ga_2,\kappa)$-club$^\ell$.

\item In  $(2)$, if $\ga_2$ carries the standing pcf structure
and $\cF$ is reasonable, then $\cF[u]$ is reasonable as well.  For
every nonempty $\gc\subseteq\ga_2$ and $f\in\cF[u]$,
$
\alpha_{\cF[u],\gc}(f)
\leq\alpha_{\cF,\gc}(f).
$

\item Under the hypotheses of clause $(2)$, if
$\cF_1\subseteq\Pi\ga_1$ is an
$(\ga_1,\kappa)$-club$^\ell$, then
\[
\operatorname{Lift}_{\ga_2}(\cF_1)=
\{f\in\Pi\ga_2:f\rest\ga_1\in\cF_1\}
\]
is an $(\ga_2,\kappa)$-club$^\ell$.

\item Assume $\cA\subseteq\Pi\ga$ is cofinal, and
$T:\Pi\ga\longrightarrow\Pi\ga$ satisfies
$f<^2T(f)$ for $f\in\Pi\ga.$
Let $c\ell_\kappa(T,\cA)$  be the set of all $g\in\Pi\ga$ for
which there is a sequence
$\bar g=\langle g_i:i<\kappa\rangle$ such that
\begin{itemize}
\item $g_i\in\cA$, for $i<\kappa$,
\item $T(g_i)<^2g_j$, for  $i<j<\kappa$,
\item $g(\theta)=\sup_{i<\kappa}g_i(\theta)$, for
$\theta\in\ga$.
\end{itemize}
Then $c\ell_\kappa(T,\cA)$ is an
$(\ga,\kappa)$-club$^1$, and hence also an
$(\ga,\kappa)$-club$^2$.

\item If $\cA\subseteq\Pi\ga$ is cofinal and
$X\in D_{\ga,\kappa}$, then there is a map
$T:\Pi\ga\longrightarrow\Pi\ga$ as in clause (5) such that
$
c\ell_\kappa(T,\cA)\subseteq X.
$
\end{enumerate}
\end{theorem}

\begin{PROOF}{\ref{1n.14}}
\emph{$(1)$:}
Let $\lambda=\lambda_\ga$ and suppose
$
\bar\cF^*=
\langle\cF^*_\theta:\theta\in\ga\rangle
$
is the coherent family constructed in Theorem~\ref{1.8}; thus
$\cF^*_\lambda$ is an $(\ga,\kappa)$-club$^1$ and, whenever
$\sigma\in\ga$ and $f\in\cF^*_\lambda$,
$
f\rest\gb_\sigma\in\cF^*_\sigma.
$
We verify every clause of Definition~\ref{1n.11} for
$\cF=\cF^*_\lambda$.

By Lemma~\ref{j0.15}, if
$\emptyset\ne\gc\subseteq\ga$ and
$\sigma=\lambda_\gc=\max\pcf(\gc)$, then
\[
\gc\backslash\gb_\sigma\in J_{<\sigma}[\gc]
\quad\text{ and }\quad
\gc\cap\gb_\sigma\in J^+_{<\sigma}[\gc].
\tag{3.5}
\]
For $f\in\cF$, let
$
f_\sigma=f\rest\gb_\sigma\in\cF^*_\sigma.
$
Then by Theorem~\ref{1.8}$(\gamma)(c)$,
\[
f\rest\gc<_{J_{<\sigma}[\gc]}g\rest\gc
\quad\Longleftrightarrow\quad
f_\sigma<_{J_{<\sigma}[\gb_\sigma]}g_\sigma.
\tag{3.6}
\]
To see this, note that the quotient order on
$\cF^*_\sigma$ is linear because its members are represented by the
normalized scale $\bar f^\sigma$.  Suppose first that the left-hand
side of (3.6) holds and set $A=\gc\cap\gb_\sigma$.  By (3.5),
$A$ is positive, hence by Lemma~\ref{j0.15},
$
\{\rho\in A:f_\sigma(\rho)\geq g_\sigma(\rho)\}
$
is $J_{<\sigma}[\gb_\sigma]$-small.  In particular,
$f_\sigma\rest A\leq_{J_{<\sigma}[\gb_\sigma]}
g_\sigma\rest A$. Then by Theorem~\ref{1.8}$(\gamma)(c)$ we have
$f_\sigma\leq_{J_{<\sigma}[\gb_\sigma]}g_\sigma$.
If $f_\sigma=_{J_{<\sigma}[\gb_\sigma]}g_\sigma$, their equality set
would contain all but a small part of $A$, contradicting the strict
comparison on $A$. Since the quotient order is linear,
$f_\sigma<_{J_{<\sigma}[\gb_\sigma]}g_\sigma$.
Conversely, if the right-hand side of (3.6) holds, by Lemma~\ref{j0.15}, its bad set has
small intersection with $A$, while
$\gc\backslash\gb_\sigma$ is small by (3.5).  Their union is the bad
set for the comparison on $\gc$, proving the left-hand side.
Similarly, we can prove the same result where $<$ is replaced by equality.

For each $\sigma$, a member of $\cF^*_\sigma$ is equivalent modulo
$J_{<\sigma}[\gb_\sigma]$ to a unique member of the normalized scale,
and its $\sigma$-coordinate is the index of that member.  Consequently by (3.6),
the trichotomy and well-foundedness items in
Definition~\ref{1n.11}(b),(c) hold, and the rank of every member is below
$\sigma=\lambda_\gc$.  Taking $\gc=\gb_\theta$ proves the coordinate
coherence in clause $(d)$.

We check the smallness.  Fix
$h\in\Pi\gc$.  By Lemma~\ref{j0.1}(d), there is a finite
set $\Theta\subseteq\pcf(\gc)$ such that
\[
\gc\subseteq\gb_\Theta
\quad \text{ and }\quad
\max\Theta=\sigma.
\tag{3.7}
\]
Extend $h\rest(\gc\cap\gb_\sigma)$ to a member of
$\Pi\gb_\sigma$, and choose
$h^*\in\cF^*_\sigma$ strictly above that extension.  If
$f\rest\gc\leq_{J_{<\sigma}[\gc]}h$, let
$
A=\{\rho\in\gc\cap\gb_\sigma:
f(\rho)\leq h(\rho)<h^*(\rho)\}.
$
By (3.5) and Lemma~\ref{j0.15}(1.4),
$\gc\cap\gb_\sigma$ is $J_{<\sigma}[\gb_\sigma]$-positive.  The
assumption on $f\rest\gc$ removes only a small subset, so $A$ remains
$J_{<\sigma}[\gb_\sigma]$-positive. By applying Theorem~\ref{1.8}$(\gamma)(c)$ to the restrictions of $f_\sigma$ and
$h^*$ to $A$, we get
$
f_\sigma\leq_{J_{<\sigma}[\gb_\sigma]}h^*.
$
Define $h^+\in\Pi\gb_\sigma$ by
$h^+(\rho)=h^*(\rho)+1$.
Then
$
f_\sigma<_{J_{<\sigma}[\gb_\sigma]}h^+.
$
Theorem~\ref{1.8}$(\gamma)(a)$, applied to $h^+$, now gives fewer
than $\sigma$ possibilities for $f_\sigma$.  For
$\rho\in\Theta\backslash\{\sigma\}$ there are at most
$|\cF^*_\rho|=\rho<\sigma$ possibilities for
$f\rest\gb_\rho$. Thus by (3.7), the restriction $f\rest\gc$ is determined by this
finite tuple, and since $\sigma$ is regular, the number of
possible restrictions is below $\sigma$.  This proves
Definition~\ref{1n.11}(e).

It remains to prove clause $(f)$.  Suppose $f_1,f_2\in\cF$,
$\theta\in\ga$, and
$
f_1\rest(\ga\backslash\theta)
<^2f_2\rest(\ga\backslash\theta).
$
Let
$
A=\{\rho\in\ga:f_1(\rho)\geq f_2(\rho)\}.
$
Then $A\subseteq\ga\cap\theta$.  If
$A\notin J_{<\theta}[\ga]$, then
 $\tau=\max\pcf(A)\in\ga$ and $\tau\geq\theta$.
By (3.5), $A\cap\gb_\tau$ is
$J_{<\tau}[\gb_\tau]$-positive.  On the other hand,
$f_1(\tau)<f_2(\tau)$, so by coordinate coherence at $\tau$, we have
$
f_1\rest\gb_\tau
<_{J_{<\tau}[\gb_\tau]}
f_2\rest\gb_\tau,
$
contradicting the positivity of $A\cap\gb_\tau$.  Thus
$A\in J_{<\theta}[\ga]$, as required.

Thus $\cF^*_\lambda$ is reasonable as a club$^1$.
Since every club$^1$ is a club$^2$, it  is reasonable as
a club$^2$ as well.

\medskip
\noindent
\emph{$(2)+(3)$:}
Fix $u\in\Pi\ga_1$.  The set $\cF[u]$ is easily seen to be
 club$^\ell$.  The rest follows from
Claim~\ref{1n.12}(2), applied to  $\cF[u]$.

\medskip
\noindent
\emph{$(4)$:}
Let $\widehat\cF=\operatorname{Lift}_{\ga_2}(\cF_1)$.  Given
$h\in\Pi\ga_2$, choose
$u\in\cF_1$ with $h\rest\ga_1<^2u$, and define
$\widehat h\in\Pi\ga_2$ by
$
\widehat h\rest\ga_1=u,
$
and
$
\widehat h(\rho)=h(\rho)+1
$
for
$\rho\in\ga_2\backslash\ga_1$.
Then $h<^2\widehat h\in\widehat\cF$, which proves cofinality of $\widehat\cF$.
Now suppose $\langle f_i:i<\kappa\rangle$ is
$<^\ell$-increasing in $\widehat\cF$ and set $f=\lim_{i<\kappa}f_i$. Then
$\langle f_i\rest\ga_1:i<\kappa\rangle$ is
$<^\ell$-increasing in $\cF_1$
and $f \rest \ga_1=\lim_{i<\kappa} f_i\rest\ga_1 \in \cF_1$.
Hence
$f \in \widehat\cF$.  This proves closure.

\medskip
\noindent
\emph{$(5)$:}
We first show that $c\ell_\kappa(T,\cA)$ is cofianl.
Let $h\in\Pi\ga$.  Recursively choose $g_i\in\cA$ for
$i<\kappa$ so that
\[
h<^2g_i
\quad\text{and}\quad
j<i\Longrightarrow T(g_j)<^2g_i.
\]
Let $g=\lim_{i<\kappa}g_i$.
Then $g \in c\ell_\kappa(T,\cA)$ and it strictly dominates $h$.
Next we show that $c\ell_\kappa(T,\cA)$ is closed.
Let $\langle f_i:i<\kappa\rangle$ be a point-wise and  non-decreasing sequence in
$c\ell_\kappa(T,\cA)$, and set
$f=\lim_{i<\kappa}f_i$. For every $i<\kappa$ chose a witnessing
sequence
$
\bar g_i=\langle g_{i,j}:j<\kappa\rangle.
$
Every $g_{i,j}$ and every $T(g_{i,j})$ is point-wise strictly below
$f_i$.  We construct $h_\varepsilon\in\cA$ for
$\varepsilon<\kappa$,
so that for every $\xi, i, j <\varepsilon$,
$T(h_\xi)<^2h_\varepsilon
$
and
$g_{i,j}<^2h_\varepsilon$.
Thus suppose that $h_\xi$'s have been chosen for all $\xi < \varepsilon$.  Clearly every function in
$
\{T(h_\xi):\xi<\varepsilon\}
\cup\{g_{i,j}:i,j<\varepsilon\}
$
is point-wise strictly below $f_\varepsilon$.
 Since
$\bar g_\varepsilon$ has point-wise limit $f_\varepsilon$ and
$|\ga|<\kappa=\cf(\kappa)$, there is $\eta_\varepsilon < \kappa$
such that $g_{\varepsilon, \eta_\varepsilon}$ dominates all these functions. Set
 $h_\varepsilon=g_{\varepsilon, \eta_\varepsilon}$.
It is evident that
$\langle h_\varepsilon:\varepsilon<\kappa\rangle$
has limit $f$, hence
$f\in c\ell_\kappa(T,\cA)$. It follows that $c\ell_\kappa(T,\cA)$ is a club$^1$.

\medskip
\noindent
\emph{$(6)$:}
By Theorem~\ref{1.8}$(\alpha)$, choose an
$(\ga,\kappa)$-club$^1$ $C\subseteq X$.  For every
$x\in\Pi\ga$, let $S(x)\in C$ be such that $x<^2S(x)$, and choose
$T(x)\in\Pi\ga$ so that
$x<^2T(x)$
and
$
S(x)<^2T(x).
$
Suppose $g\in c\ell_\kappa(T,\cA)$ is witnessed by
$\langle g_i:i<\kappa\rangle$.  Then
\[
g_i<^2S(g_i)<^2T(g_i)<^2g_{i+1}.
\]
Thus $\langle S(g_i):i<\kappa\rangle$ is a point-wise strictly
increasing sequence in $C$ and has the same limit as
$\langle g_i:i<\kappa\rangle$.  Since $C$ is closed, this limit
belongs to $C\subseteq X$.
\end{PROOF}

By Discussion~\ref{a29},
the projected family need not itself be closed. However in the next claim,
we  show that reasonable
clubs have cofinally many lower restrictions whose exact tail fibers
are cofinal.

\begin{claim}
\label{1n.15}
Assume Hypotheses~\ref{1.6} and \ref{1.61}, let
$\cF$ be a reasonable $(\ga,\kappa)$-club$^\ell$, and let
$\theta\in\ga\backslash\{\lambda_\ga\}$.  Let
$
\gc_\theta=\ga\backslash\theta^+
$
and, for $u\in\cF\rest\gb_\theta$, set
$
\operatorname{Ext}_\theta(u)=
\{g\rest\gc_\theta:g\in\cF
\text{ and }g\rest\gb_\theta=u\}.
$
Then
\[
\cG_\theta[\cF]=
\{u\in\cF\rest\gb_\theta:
\operatorname{Ext}_\theta(u)
\text{ is cofinal in }\Pi\gc_\theta\}
\]
is cofinal in $\Pi\gb_\theta$ and has cardinality at most $\theta$.
Moreover, there is a reasonable
$(\ga,\kappa)$-club$^\ell$ $\cF^\uparrow\subseteq\cF$ such that
$
\cF^\uparrow\rest\gb_\theta
\subseteq\cG_\theta[\cF].
$
\end{claim}

\begin{PROOF}{\ref{1n.15}}
Let
$
\cB_\theta=\cF\rest\gb_\theta.
$
Since
$\lambda_{\gb_\theta}=\max\pcf(\gb_\theta)=\theta$,
by Claim~\ref{1n.12}(2),
$
|\cB_\theta|\leq\theta.
$
For each
$u\in\cB_\theta\backslash\cG_\theta[\cF]$, let
$h_u\in\Pi\gc_\theta$  witness the failure of cofinality, thus
\[
g\in\cF\text{ and }g\rest\gb_\theta=u
\quad\Longrightarrow\quad
h_u\nleq g\rest\gc_\theta.
\tag{3.8}
\]
Define $h^*\in\Pi\gc_\theta$ by
$
h^*(\sigma)=
\sup\{h_u(\sigma):
u\in\cB_\theta\backslash\cG_\theta[\cF]\},
$
and set
$
\cF^\uparrow=
\{g\in\cF:h^*<^2g\rest\gc_\theta\}.
$
This set is easily seen to be a club$^\ell$,
and by Claim~\ref{1n.12}(2), it is reasonable.

We show that $\cF^\uparrow\rest\gb_\theta\subseteq\cG_\theta[\cF].$
Let $g\in\cF^\uparrow$ and set
$u=g\rest\gb_\theta$.  If
$u\notin\cG_\theta[\cF]$, then by (3.8),
$
h_u\nleq g\rest\gc_\theta.
$
But on the other hand,
$
h_u\leq h^*<^2g\rest\gc_\theta,
$
a contradiction.

Finally let $v\in\Pi\gb_\theta$.  Extend it to
$x\in\Pi\ga$ so that
$v<^2x\rest\gb_\theta$ and
$h^*<^2x\rest\gc_\theta$, and choose
$g\in\cF$ with $x<^2g$.  Then
$g\in\cF^\uparrow$ and
$
v<^2g\rest\gb_\theta\in\cG_\theta[\cF],
$
so $\cG_\theta[\cF]$ is cofinal. Further, its cardinality is at most
$|\cB_\theta|\leq\theta$.
\end{PROOF}

\begin{claim}
\label{1n.29}
Assume Hypotheses~\ref{1.6} and \ref{1.61}.  Let
$\cF_*\subseteq\Pi\ga$ be a reasonable
$(\ga,\kappa)$-club$^\ell$, let $\partial\in\ga$, and let
$
\bar f^\partial=
\langle f^\partial_\alpha:\alpha<\partial\rangle
$
be a  scale on $\Pi\gb_\partial$ satisfying
$\circledast^{\gb_\partial}_{\bar f^\partial}$ and
$f^\partial_\alpha(\partial)=\alpha$.  Then the set
$
B(\cF_*,\bar f^\partial)=
\{f\in\cF_*: f(\partial)\notin
\flat_\kappa(\bar f^\partial),\text{ or }
\delta=f(\partial)\in\flat_\kappa(\bar f^\partial)
\text{ and }
f\rest\gb_\partial
\ne_{J_{<\partial}[\gb_\partial]}
f^\partial_\delta\}
$
is not $(\ga,\kappa)$-stationary.
\end{claim}

\begin{PROOF}{\ref{1n.29}}
Choose the other scales by Lemma~\ref{1.7} to complete
$\bar f^\partial$ into a pcf-system $\mathbf f$ as in
Definition~\ref{a24}. Let
$
\cC_\partial=
\cF_{\mathbf f,\kappa,\partial}
\subseteq\Pi\gb_\partial
$
be its associated club. By Conclusion~\ref{1.13},
$\cC_\partial$ is a
$(\gb_\partial,\kappa)$-club$^1$, and by its definition, every
$u\in\cC_\partial$ has the form
$
u=_{J_{<\partial}[\gb_\partial]}
f^\partial_\delta$
for some
$\delta\in\flat_\kappa(\bar f^\partial).
$
Since $\{\partial\}$ is
$J_{<\partial}[\gb_\partial]$-positive and the scale is normalized,
$
u(\partial)=f^\partial_\delta(\partial)=\delta.
$
Set
\[
\widehat{\cC}_\partial=
\{f\in\Pi\ga:
f\rest\gb_\partial\in\cC_\partial\}.
\]
By Theorem~\ref{1n.14}(4),
$\widehat{\cC}_\partial$ is an
$(\ga,\kappa)$-club$^1$, and hence
$
\cH=\cF_*\cap\widehat{\cC}_\partial
$
is an $(\ga,\kappa)$-club$^\ell$.
For $f\in\cH$, we have
$
\delta=f(\partial)\in\flat_\kappa(\bar f^\partial)
$
and
$
f\rest\gb_\partial
=_{J_{<\partial}[\gb_\partial]}
f^\partial_\delta.
$
Thus $\cH$ is a club disjoint from $B(\cF_*,\bar f^\partial)$.
\end{PROOF}

\section{Fodor-type theorems}
Through this section we always assume hypotheses~\ref{1.6} and \ref{1.61} hold.
\begin{definition}
\label{x.1}
Assume $\theta\in\ga$, $\cS\subseteq\Pi\ga$, and
$R:\cS\longrightarrow\theta$. We say $R$ is
\emph{regressive at $\theta$} if $R(f)<f(\theta)$, for all $f \in \cS.$
\end{definition}
We first prove the following, whose proof is essentially the same as in Fodor's lemma.

\begin{theorem}
\label{c4}
Assume $\cS\subseteq\Pi\ga$ is $(\ga,\kappa)$-stationary,
$\theta=\min(\ga)$, and $R:\cS\longrightarrow\theta$ is
regressive at $\theta$.  Then, for some $\gamma<\theta$, the set
\[
\cS_\gamma=\{f\in\cS:R(f)=\gamma\}
\tag{4.1}
\]
is $(\ga,\kappa)$-stationary.
\end{theorem}

\begin{PROOF}{\ref{c4}}
Suppose toward a contradiction that $\cS_\gamma$ is not stationary, for every $\gamma<\theta$.
By Theorem~\ref{1.8}$(\alpha)$, so for
each $\gamma<\theta$ we may choose an
$(\ga,\kappa)$-club$^2$ $\cF_\gamma$ such that
$
\cF_\gamma\cap\cS_\gamma=\emptyset.
$
Let $\cF$ be the diagonal intersection of the clubs  $\cF_\gamma$ defined as
\[
\cF=
\{f\in\Pi\ga:(\forall\gamma<f(\theta))\ f\in\cF_\gamma\}.
\]
We first show  that $\cF$ is a club$^2$.
To show it is cofinal, let $h\in\Pi\ga$. We recursively choose a
point-wise strictly increasing sequence
$\langle f_i:i<\kappa\rangle$ as follows. Thus suppose that $i<\kappa$ and we have chosen $f_j$ for $j<i$.  Let $u_i$ be a strict
point-wise upper bound of $h$ and of $\{f_j:j<i\}$.  Since
$u_i(\theta)<\theta=\min(\ga)$, by Observation~\ref{1.5},
$
\mathscr E_i=\bigcap_{\gamma<u_i(\theta)}\cF_\gamma
$
is a club$^2$.  Let $f_i\in\mathscr E_i$ be such that $u_i<^2f_i$.
Set $f=\lim_{i<\kappa}f_i$. Clearly $h <^2 f$. We show that $f \in \cF$. Thus suppose that  $\gamma<f(\theta)$. Then
$\gamma<u_i(\theta)$ for all sufficiently large $i$, hence a tail of
$\langle f_i:i<\kappa\rangle$ belongs to $\cF_\gamma$.  As
$\cF_\gamma$ is closed, $f\in\cF_\gamma$, as requested.
Next we show that $\cF$ is closed. Thus suppose that $\langle f_i:i<\kappa\rangle$ is a point-wise strictly
increasing sequence from $\cF$, and set $f=\lim_i f_i$. We show that $f \in \cF$.  Let
$\gamma<f(\theta)$. Choose $i_0$ such that
$\gamma<f_{i_0}(\theta)$.  Then $f_i\in\cF_\gamma$ for every
$i\geq i_0$, and hence $f\in\cF_\gamma$.

Thus as $\cS$ is stationary, we can fix some
 $f\in\cS\cap\cF$.  Let
$\gamma=R(f)$.  Then clearly $f \in \cF_\gamma \cap \cS_\gamma$, a contradiction.
\end{PROOF}

\begin{claim}
\label{c6}
Suppose $\cF$ is a reasonable $(\ga,\kappa)$-club$^\ell$,
$\theta\in\ga$, and  $f\in\Pi\ga$.  Then there is a function
$g\in\cF$ with $f<^2g$ such that the following interpolation property
holds:  For every finite $\Theta\subseteq\ga\cap\theta$ there is a
finite $\Lambda\subseteq\ga\cap\theta$ such that
\begin{enumerate}
\item $\Theta\subseteq\Lambda$,

\item  for every
$u\in\Pi\gb_\Lambda$, there is an $h\in\cF$ such that:
\begin{align}
u&<^2h\rest\gb_\Lambda,\tag{4.2}\\
f\rest(\ga\backslash\gb_\Lambda)
&<^2h\rest(\ga\backslash\gb_\Lambda)
<^2g\rest(\ga\backslash\gb_\Lambda).
\tag{4.3}
\end{align}
\end{enumerate}
\end{claim}

\begin{remark}
\label{c7}
Given a finite set $\Theta_1\subseteq\ga\cap\theta$, we can apply Claim~\ref{c6} to
$\Theta\cup\Theta_1$; consequently we can require that $\Lambda$
satisfies $\Theta_1\subseteq\Lambda$.
\end{remark}

\begin{PROOF}{\ref{c6}}
We prove the claim  by induction on $\theta$.
In the proof we use the easy partition fact that
if
$\emptyset\ne\gd\subseteq\ga$, $\cP\subseteq\Pi\gd$ is point-wise
cofinal, $\tau<\min(\gd)$  and
$
\cP=\bigcup_{i<\tau}\cP_i,
$
Then some $\cP_i$ is point-wise cofinal.

\smallskip
\noindent
\emph{Base case: $\theta=\min(\ga)$.}
Let $h,g\in\cF$ be such that
$
f<^2h<^2g.
$
Note that $\ga\cap\theta=\emptyset$, thus $\Theta=\Lambda=\emptyset$,
$\gb_\Lambda=\emptyset$, and $h$ witnesses (4.2)--(4.3).

\smallskip
\noindent
\emph{Successor case.}
Assume that $\max(\ga\cap\theta)=\sigma$ exists. Set
$
\cP=\cF\rest\gb_\sigma.
$
It is point-wise cofinal in $\Pi\gb_\sigma$, and by Claim~\ref{1n.12}(2), applied to
$\gb_\sigma$, we have
$|\cP|\leq\sigma$.
For each $p\in\cP$, define $f^p\in\Pi\ga$ by
\[
f^p(\rho)=
\begin{cases}
\max\{f(\rho),p(\rho)\},&\rho\in\gb_\sigma,\\
f(\rho),&\rho\notin\gb_\sigma.
\end{cases}
\tag{4.4}
\]
By applying the induction hypothesis at $\sigma$ to $f^p$, we get
an upper function $g^p\in\cF$.
Now, if $\rho\in\ga\backslash\theta$, then
$\sigma<\theta\leq\rho$ and $|\cP|\leq\sigma<\rho$, thus
\[
\sup\{g^p(\rho)+1:p\in\cP\}<\rho.
\]
Consequently there is a function $w\in\Pi\ga$ which strictly
dominates the functions $\{f\} \cup \{g^p \rest \ga\backslash\theta: p \in \cP    \}$ everywhere. Let $g\in\cF$ be such that $w<^2g$.  Then
\[
g^p\rest(\ga\backslash\theta)
<^2g\rest(\ga\backslash\theta)
\qquad(p\in\cP).
\tag{4.5}
\]
By  Definition~\ref{1n.11}(f), for each $p\in\cP$
we can choose  a finite set $\Theta_p\subseteq\ga\cap\theta$ such that
\[
g^p\rest(\ga\backslash\gb_{\Theta_p})
<^2g\rest(\ga\backslash\gb_{\Theta_p}).
\tag{4.6}
\]
Note that $\cP=\bigcup \{\cP_{\Theta}: \Theta \in [\ga\cap\theta]^{<\omega}    \}$,
where $\cP_{\Theta}=\{p \in \cP: \Theta_p=\Theta    \}$,
hence by the partition fact stated above, there exists a  finite  set $\Theta_*$ such that
$
\cP_*=\cP_{\Theta_*}
$
is  point-wise cofinal in $\Pi\gb_\sigma$.
Now fix a finite set $\Theta\subseteq\ga\cap\theta$.  For each
$p\in\cP_*$, by applying the induction hypothesis
at $\sigma$ to
$
(\Theta\cup\Theta_*)\cap\sigma,
$
we can find a finite set $\Lambda_p\subseteq\ga\cap\sigma$ as requested there. Thus using the partition fact as above, we can find a finite set $\Lambda_*$ for which
$
\cP_{**}=\{p\in\cP_*:\Lambda_p=\Lambda_*\}
$
is point-wise cofinal in $\Pi\gb_\sigma$.  Set
$
\Lambda=\Lambda_*\cup\{\sigma\}.
$ We show that $\Lambda$ is as required.
Clearly
$\Theta\cup\Theta_*\subseteq\Lambda\subseteq\ga\cap\theta$.
Now let $u\in\Pi\gb_\Lambda$.  Let $p\in\cP_{**}$ such that
\[
u\rest\gb_\sigma<^2p.
\tag{4.7}
\]
By apply the induction hypothesis for $f^p,g^p,\Lambda_*$ to
$u\rest\gb_{\Lambda_*}$, we get some $h\in\cF$ such that
\begin{align}
u\rest\gb_{\Lambda_*}&<^2h\rest\gb_{\Lambda_*},\tag{4.8}\\
f^p\rest(\ga\backslash\gb_{\Lambda_*})
&<^2h\rest(\ga\backslash\gb_{\Lambda_*})
<^2g^p\rest(\ga\backslash\gb_{\Lambda_*}).
\tag{4.9}
\end{align}
Using (4.4), (4.7), and
(4.9), we have $u<^2p<^1f^p<^2h$ on $\gb_\sigma\backslash\gb_{\Lambda_*}$.
Then using (4.8), we conclude that
(4.2) holds on
$\gb_\Lambda=\gb_{\Lambda_*}\cup\gb_\sigma$.  On the other hand, we have $f^p=f$ outside
$\gb_\Lambda$. Then using (4.6) and (4.9) we get (4.3).
This completes the successor case.

\smallskip
\noindent
\emph{Limit case.}
Assume that $\ga\cap\theta$ is nonempty and has no last member.  For
each $\sigma\in\ga\cap\theta$, we apply the induction hypothesis at
$\sigma$ to $f$, to get some $g_\sigma\in\cF$.  The family $\langle g_\sigma: \sigma \in \ga\cap\theta  \rangle$
has size less than $\kappa<\min(\ga)$, so it has a strict point-wise
upper bound in $\Pi\ga$.  Let $g\in\cF$ be strictly above this bound
and above $f$. We show that this $g$ is as required.

Thus suppose that $\Theta\subseteq\ga\cap\theta$ is finite. Let
$\sigma\in\ga\cap\theta$ be above every member of $\Theta$.  By applying the
interpolation property of $g_\sigma$ at $\sigma$ to $\Theta$, we get a finite set $\Lambda\subseteq\ga\cap\sigma$.
Now suppose $u\in\Pi\gb_\Lambda$.  The induction hypothesis gives a function $h \in \cF$ at $\sigma$. This $h$ satisfies (4.2) and (4.3) at $\theta$ as well.
\end{PROOF}
We now prove a  version of Fodor's lemma at an arbitrary coordinate. The result is not as general as theorem \ref{c4}, and
 is obtained after deleting a finite union of lower generators. In the next section we study hypotheses under which that deletion can be avoided.
\begin{theorem}
\label{c9}
Suppose $\cS\subseteq\Pi\ga$ is $(\ga,\kappa)$-stationary,
$\theta\in\ga$, and  $R:\cS\longrightarrow\theta$ is regressive at
$\theta$.  Then there are a $\gamma<\theta$ and a finite set
$\Lambda\subseteq\ga\cap\theta$ such that
$
\cS_{<\gamma}\rest(\ga\backslash\gb_\Lambda)
$
is $(\ga\backslash\gb_\Lambda,\kappa)$-stationary$^2$, where
\[
\cS_{<\gamma}=\{f\in\cS:R(f)<\gamma\}.
\tag{4.10}
\]
\end{theorem}

\begin{PROOF}{\ref{c9}}
Using Theorem~\ref{1n.14}(1), let  $\cF$ be
a reasonable $(\ga,\kappa)$-club$^1$. Suppose toward a contradiction
that for every $\gamma<\theta$ and every finite
$\Lambda\subseteq\ga\cap\theta$ the set
\[
\cS_{<\gamma}\rest(\ga\backslash\gb_\Lambda)
\]
is not $(\ga\backslash\gb_\Lambda,\kappa)$-stationary$^2$.
For each such pair choose an
$(\ga\backslash\gb_\Lambda,\kappa)$-club$^2$
$\cH_{\gamma,\Lambda}\subseteq\Pi(\ga\backslash\gb_\Lambda)$ such that
\[
\cH_{\gamma,\Lambda}\cap
\bigl(\cS_{<\gamma}\rest
(\ga\backslash\gb_\Lambda)\bigr)=\emptyset.
\tag{4.11}
\]
For each $\gamma<\theta$ set
\[
\cC_\gamma=
\cF\cap
\bigcap_{\Lambda\in[\ga\cap\theta]^{<\aleph_0}}
\operatorname{Lift}_{\ga}(\cH_{\gamma,\Lambda}).
\]
By
Observation~\ref{1.5} and Theorem~\ref{1n.14}(4),
$\cC_\gamma$ is a club$^2$, hence using Claim~\ref{1n.12}(2),
$\cC_\gamma$ is reasonable, and in particular,
\[
h\in\cC_\gamma
\quad\Longrightarrow\quad
h\rest(\ga\backslash\gb_\Lambda)
\in\cH_{\gamma,\Lambda}
\tag{4.12}
\]
for every finite $\Lambda\subseteq\ga\cap\theta$.
For each $\gamma<\theta$ and $x\in\Pi\ga$,
Claim~\ref{c6} applied to $\cC_\gamma$ and $x$, gives us an upper
function $G_\gamma(x)\in\cC_\gamma$ such that
$
x<^2G_\gamma(x),
$
and $G_\gamma(x)$ has the interpolation properties (4.2)--(4.3), where $\cF$ is replaced with
$\cC_\gamma$.
 For $x\in\Pi\ga$, define
$u_x\in\Pi\ga$ by
\[
u_x(\rho)=
\begin{cases}
x(\rho)+1,&\rho<\theta,\\[2mm]
\displaystyle\sup\bigl(\{x(\theta)+1\}\cup
\{G_\gamma(x)(\theta)+1:\gamma\leq x(\theta)\}\bigr),
&\rho=\theta,\\[2mm]
\displaystyle\sup\bigl(\{x(\rho)+1\}\cup
\{G_\gamma(x)(\rho)+1:\gamma<\theta\}\bigr),
&\rho>\theta.
\end{cases}
\]
As $\cF$ is cofinal,  we can find $G(x)\in\cF$ such that $u_x<^2G(x)$.  It then follows that
\begin{align}
x&<^2G(x),\tag{4.13}\\
G_\gamma(x)(\rho)&<G(x)(\rho)
&&\text{if }\rho>\theta\text{ and }\gamma<\theta,\tag{4.14}\\
G_\gamma(x)(\theta)&<G(x)(\theta)
&&\text{if }\gamma\leq x(\theta).\tag{4.15}
\end{align}

By Theorem~\ref{1n.14}(5),
$
\cX=c\ell_\kappa(G,\cF)
$
is an $(\ga,\kappa)$-club$^1$.  We show that
$\cS\cap\cX=\emptyset$, which contradicts the stationarity of $\cS$.
Assume, by the way of contradiction that $f_*\in\cS\cap\cX$.  Let
 $\langle f_i:i<\kappa\rangle$ witness
$f_* \in c\ell_\kappa(G,\cF)$, thus each $f_i\in\cF$ and for all $i<j<\kappa$
\begin{align}
&G(f_i)<^2f_j,\tag{4.16}\\
&f_*=\lim_{i<\kappa}f_i.\tag{4.17}
\end{align}
By (4.13) and (4.16), for all $i<j<\kappa$,
$
f_i<^2G(f_i)<^2f_j<^2G(f_j).
$
It follows that $\langle G(f_i):i<\kappa\rangle$ is point-wise strictly
increasing with limit $f_*$, and hence as $\cF$ is a club,
$
f_*\in\cF.
$
Let
$
\gamma=R(f_*)+1.
$
The sequence $\langle f_i(\theta):i<\kappa\rangle$ is strictly increasing,
so $f_*(\theta)$ is a limit ordinal. As $R$ is regressive,
$\gamma<f_*(\theta)<\theta$.
Let $i_0<\kappa$ be such that $\gamma\leq f_{i_0}(\theta)$. Then
$\gamma\leq f_i(\theta)$ for all $i\geq i_0$.  Thus by
(4.14) and (4.15),
$
G_\gamma(f_i)\rest(\ga\backslash\theta)
<^2G(f_i)\rest(\ga\backslash\theta)
$
for all $i\geq i_0.$
By
Definition~\ref{1n.11}(f), for every $i\geq i_0$ there is a finite
$\Theta_i\subseteq\ga\cap\theta$ such that
\[
G_\gamma(f_i)\rest(\ga\backslash\gb_{\Theta_i})
<^2G(f_i)\rest(\ga\backslash\gb_{\Theta_i}).
\tag{4.18}
\]

By the choice of $G_\gamma(f_i)$, given the finite
 set $\Theta_i$, we can find a finite set
$\Lambda_i\subseteq\ga\cap\theta$ containing $\Theta_i$ as in Claim~\ref{c6}.  As
 $|[\ga]^{< \omega}| < \kappa$, there is an unbounded
$I\subseteq\kappa\backslash i_0$ and a fixed finite $\Lambda_*$ such
that
$
\Lambda_i=\Lambda_*$
for all $i\in I.$
Let $\langle i_\xi:\xi<\kappa\rangle$ enumerate $I$ in increasing order.

We define functions $h_\xi\in\cC_\gamma$ for $\xi<\kappa$ by induction on $\xi$ as follows.
Thus suppose that we have defined them for all $\eta<\xi$. Set
\[
v_\xi(\rho)=
\sup_{\eta<\xi}(h_\eta(\rho)+1)
\qquad(\rho\in\gb_{\Lambda_*}),
\]
where, by convention,  the empty supremum is $0$.  Then
$v_\xi \in \Pi\gb_{\Lambda_*}$.
By  Claim~\ref{c6}(2), for the $v_\xi$ as above, we can find
 $h_\xi\in\cC_\gamma$ such that
\begin{align}
v_\xi&<^2h_\xi\rest\gb_{\Lambda_*},\tag{4.19}\\
f_{i_\xi}\rest(\ga\backslash\gb_{\Lambda_*})
&<^2h_\xi\rest(\ga\backslash\gb_{\Lambda_*})
<^2G_\gamma(f_{i_\xi})
\rest(\ga\backslash\gb_{\Lambda_*}).
\tag{4.20}
\end{align}
We show that the sequence $\langle h_\xi:\xi<\kappa\rangle$ is point-wise strictly
increasing.  On $\gb_{\Lambda_*}$ this follows from the definition of $v_\xi$ and (4.19).
On the other hand, for $\eta<\xi$ and using (4.16), (4.18) and (4.20) we have
\begin{align*}
h_\eta
<^2G_\gamma(f_{i_\eta})
<^2G(f_{i_\eta})
<^2f_{i_\xi}
<^2h_\xi
\end{align*}
on  $\ga\backslash\gb_{\Lambda_*}$.
Let $h=\lim_{\xi<\kappa}h_\xi$, and note that as $\cC_\gamma$ is a club$^2$,
$
h\in\cC_\gamma.
$
Further application of items (4.16), (4.18) and (4.20),  gives us
\[
f_{i_\xi}<^2h_\xi<^2G_\gamma(f_{i_\xi})
<^2G(f_{i_\xi})<^2f_{i_{\xi+1}}.
\]
on  $\ga\backslash\gb_{\Lambda_*}$, hence by (4.17),
$
h\rest(\ga\backslash\gb_{\Lambda_*})
=f_*\rest(\ga\backslash\gb_{\Lambda_*}).
$
Thus by (4.12),  $f_*\rest(\ga\backslash\gb_{\Lambda_*}) \in \cH_{\gamma,\Lambda_*}.$
\ On the other hand, since
$R(f_*)<\gamma$, we have $f_*\in\cS_{<\gamma}$, hence
$h\rest(\ga\backslash\gb_{\Lambda_*})=f_*\rest(\ga\backslash\gb_{\Lambda_*}) \in \cS_{<\gamma}\rest(\ga\backslash\gb_{\Lambda_*})$.  This contradicts
(4.11), and completes the proof.
\end{PROOF}

\section{Factorization and admissible cuts}

In this section we impose some extra conditions which allow us to extend Fordor theorem
in a more general context. For this reason we introduce admissible cuts and show that
 the
Fodor theorem needs only a small cofinal family of admissible cuts,
not the interpolation property.
\begin{definition}
\label{d1}
Let $\theta\in\ga$.
\begin{enumerate}
\item A nonempty proper initial segment $\gc$ of $\ga$  is an
\emph{admissible cut} if
\begin{enumerate}
\item[$(a)$] $\gc=\pcf(\gc)$ and
$\gd_\gc=\pcf(\gd_\gc)$, where $\gd_\gc=\ga\backslash\gc$;
\item[$(b)$] If
$
\lambda_\gc=\max\pcf(\gc)=\max(\gc),
$
then
$
\lambda_\gc<\min(\gd_\gc).
$
\end{enumerate}
It is an \emph{admissible cut below $\theta$} if, in addition,
$\gc\subseteq\ga\cap\theta$.

\item A family $\cA$ of admissible cuts below $\theta$ is a
\emph{cofinal admissible cut system} if:
\begin{enumerate}
\item[$(a)$] $0<|\cA|<\kappa$;
\item[$(b)$] for every finite
$\Theta\subseteq\ga\cap\theta$ there is a $\gc\in\cA$ such that
$\gb_\Theta\subseteq\gc.$
\end{enumerate}

\item A cofinal admissible cut system $\cA$ is an
\emph{interpolating cut system} if, whenever $\cF$ is a reasonable
$(\ga,\kappa)$-club$^\ell$ and $f\in\Pi\ga$, there is
$g\in\cF$ with $f<^2g$ such that, for every finite
$\Theta\subseteq\ga\cap\theta$, there is
$\gc\in\cA$ such that $\gb_\Theta\subseteq\gc$ and
\[
(\forall u\in\Pi\gc)(\exists h\in\cF)
\left[
\begin{array}{l}
u<^2h\rest\gc,\\
f\rest\gd_\gc<^2h\rest\gd_\gc
<^2g\rest\gd_\gc
\end{array}
\right].
\tag{5.1}
\]

\item The pair $(\ga,\theta)$ is \emph{nice} if it admits an
interpolating cut system.
\end{enumerate}
\end{definition}
For an admissible cut $\gc$, we can apply Theorem~\ref{1.8} to $\gc$
and $\gd_\gc$, since both are pcf-closed and satisfy the same size
assumption on $\kappa$.

The following also follows from Theorem~\ref{d13}.
\begin{claim}
\label{d3}
Assume that $\cA$ is an interpolating cut system for
$(\ga,\theta)$, $\cS\subseteq\Pi\ga$ is
$(\ga,\kappa)$-stationary and
$R:\cS\longrightarrow\theta$ is regressive at $\theta$.
Then there are $\gamma<\theta$ and $\gc\in\cA$ such that
$
\cS_{<\gamma}\rest\gd_\gc
$
is
$(\gd_\gc,\kappa)$-stationary.
\end{claim}
\begin{proof}
By Definition~\ref{d1}(3), $\cA$ is a cofinal admissible cut system,
so Theorem~\ref{d13} gives $\gamma<\theta$ such that $\cS_{<\gamma}$
is stationary. For any $\gc\in\cA$ and any $(\gd_\gc,\kappa)$-club$^1$
$\cD$, Theorem~\ref{1n.14}(4) gives that $\operatorname{Lift}_{\ga}(\cD)$
is a club$^1$. It meets $\cS_{<\gamma}$, so $\cD$ meets
$\cS_{<\gamma}\rest\gd_\gc$.
\end{proof}
\begin{definition}
Assume $\gc\subseteq\ga$ and $\gd=\ga\backslash\gc$.  If
$X\subseteq\Pi\ga$, $u\in\Pi\gc$, and $v\in\Pi\gd$, then we set
\begin{itemize}
\item $X[u]=\{v\in\Pi\gd:u\cup v\in X\},$
\item $X^v=\{u\in\Pi\gc:u\cup v\in X\}.$
\end{itemize}
\end{definition}
The next lemma can be proved easily.
\begin{claim}
\label{d5}
Assume $\ga=\gc\mathbin{\dot\cup}\gd$, i.e., $\ga$  is the disjoint union of $\gc$ and $\gd$.
\begin{enumerate}
\item If $X\subseteq\Pi\ga$ is closed under $<^1$-increasing
$\kappa$-sequences, then every $X[u]$ and $X^v$ is
closed under such sequences.

\item If, in addition, $X[u]$ is point-wise cofinal in $\Pi\gd$, then
$X[u]$ is a $(\gd,\kappa)$-club$^1$; similarly for $X^v$.
\end{enumerate}
\end{claim}

\begin{PROOF}{\ref{d5}}
(1). Suppose $\langle v_i:i<\kappa\rangle$ is point-wise and non-decreasing in
$X[u]$.  Then the sequence
$\langle u\cup v_i:i<\kappa\rangle$ is point-wise and non-decreasing in
$X$, and by our assumption
\[
\lim_{i<\kappa}(u\cup v_i)= u\cup\lim_{i<\kappa}v_i \in X.
\]
This proves the claim for $X[u]$;
the proof for $X^v$ is identical.

(2). This follows immediately
from the definition of club$^1$.
\end{PROOF}

\begin{claim}
\label{d11}
Assume that $\gc\subsetneq\ga$ is an admissible cut,
$\gd=\ga\backslash\gc$, and  $X\in D_{\ga,\kappa}$.  There are
club$^1$ sets
$
\cC\subseteq\Pi\gc$
and
$\cD\subseteq\Pi\gd$
such that
$
\{u\cup v:u\in\cC,\ v\in\cD\}\subseteq X.
$
\end{claim}

\begin{PROOF}{\ref{d11}}
Choose an $(\ga,\kappa)$-club$^1$ $\cF\subseteq X$ and a reasonable
club$^1$ $\cF_*$ given by Theorem~\ref{1n.14}(1). By Observation~\ref{1.5}
and Claim~\ref{1n.12}(2), $\cF\cap\cF_*$ is a reasonable club$^1$ in
$X$, so we may assume that $\cF$ is reasonable.
Let
$
\cU=\cF\rest\gc.
$
since $\gc=\pcf(\gc)$,
by Claim~\ref{1n.12}(2),
$
|\cU|\leq\lambda_\gc<\min(\gd).
$

Let us say $u\in\cU$ is \emph{good} if
$\cF[u]$ is point-wise cofinal in $\Pi\gd$, otherwise it is bad.
For every bad $u\in\cU$, choose $q_u\in\Pi\gd$ such that no
member of $\cF[u]$ strictly dominates $q_u$.  Define $q^*$ on $\gd$ by
\[
q^*(\rho)=
\sup\{q_u(\rho)+1:u\in\cU\text{ is bad}\}
\]
and set $q^*(\rho)=0$, if there are no bad members.
Since for every $\rho \in \gd$,  $|\cU|\leq\lambda_\gc<\min(\gd) \leq \rho$, we have
$q^*\in\Pi\gd$.
It is clear that
$
\cF^\uparrow=
\{f\in\cF:q^*<^2f\rest\gd\}
$
 is an $(\ga,\kappa)$-club$^1$.
 Let
$
\cC=\cF^\uparrow\rest\gc.
$
Note that each $u\in\cC$ is good, as otherwise $q_u<^2 f\rest\gd\in\cF[u]$,
where $f\in\cF^\uparrow$ is such that
$f\rest\gc=u$, and this contradicts the choice of $q_u$.
We next show that $\cC$ is a club$^1$ in $\Pi\gc$.  It is cofinal:
given $u_0\in\Pi\gc$, extend it to a function on $\ga$ which is
strictly above $q^*$ on $\gd$, and choose a member of $\cF$ strictly
above that extension.

For closure, let $\langle u_i:i<\kappa\rangle$ be point-wise
non-decreasing in $\cC$, and put $u=\lim_i u_i$. Since every $u_i$ is
good, recursively choose $v_i\in\cF[u_i]$ so that
\[
q^*<^2v_i
\quad\text{and}\quad
j<i\Longrightarrow v_j<^2v_i.
\]
Then $\langle u_i\cup v_i:i<\kappa\rangle$ is point-wise
non-decreasing in $\cF$. Its limit $u\cup v$ belongs to $\cF$, where
$v=\lim_i v_i$, and $q^*<^2v$.  Hence
$u\cup v\in\cF^\uparrow$ and $u\in\cC$. This proves closure.

By  Claim~\ref{d5}, for every $u\in\cC$,  $\cF[u]$ is a
$(\gd,\kappa)$-club$^1$, hence by  Observation~\ref{1.5}
$
\cD=\bigcap_{u\in\cC}\cF[u]\subseteq\Pi\gd
$
is club$^1$.
Finally note that if $u\in\cC$ and $v\in\cD$, then
$v\in\cF[u]$, so $u\cup v\in\cF\subseteq X$.  The claim follows.
\end{PROOF}
The next claim immediately follows from Claim~\ref{d11}.
\begin{claim}
\label{d8}
Assume $\gc\subsetneq\ga$ is an admissible cut and
$\gd=\ga\backslash\gc$.
\begin{enumerate}
\item 
$X\subseteq\Pi\ga$ belongs to $D_{\ga,\kappa}$ if and only if there
are club$^1$ sets $\cC\subseteq\Pi\gc$ and
$\cD\subseteq\Pi\gd$ such that
\[
\cC\otimes\cD:=
\{u\cup v:u\in\cC,\ v\in\cD\}\subseteq X.
\]

\item If $X\in D_{\ga,\kappa}$, then
$
X\rest\gd\in D_{\gd,\kappa}
$
and
$
X\rest\gc\in D_{\gc,\kappa}.
$

\item Assume $S\subseteq\Pi\ga$ and set
\[
B_S=\{v\in\Pi\gd:S^v
\text{ is }(\gc,\kappa)\text{-stationary}\}.
\]
If $B_S$ is $(\gd,\kappa)$-stationary, then $S$ is
$(\ga,\kappa)$-stationary.  Similarly, if
$
A_S=\{u\in\Pi\gc:S[u]
\text{ is }(\gd,\kappa)\text{-stationary}\}
$
is $(\gc,\kappa)$-stationary, then $S$ is
$(\ga,\kappa)$-stationary.

\item A set $S\subseteq\Pi\ga$ is $(\ga,\kappa)$-stationary if and
only if it meets every club of the form $\cC\otimes\cD$.
\end{enumerate}
\end{claim}
We are now ready to prove an unconditional version of Fodor theorem for cofinal cuts.
\begin{theorem}
\label{d13}
Assume that $\cA$ is a cofinal admissible cut system for
$(\ga,\theta)$.  If $\cS\subseteq\Pi\ga$ is
$(\ga,\kappa)$-stationary and
$R:\cS\longrightarrow\theta$ is regressive at $\theta$, then for
some $\gamma<\theta$ the set
$
\cS_{<\gamma}=\{f\in\cS:R(f)<\gamma\}
$
is $(\ga,\kappa)$-stationary.
\end{theorem}

\begin{PROOF}{\ref{d13}}
Suppose toward a contradiction that $\cS_{<\gamma}$ is non-stationary
for every $\gamma<\theta$.  Fix  a reasonable
$(\ga,\kappa)$-club$^1$ $\cF_*$, and note that it is also a reasonable
club$^2$.
Then
$
\cS^*=\cS\cap\cF_*
$
is stationary.
For $\gc\in\cA$ and $u\in\cF_*\rest\gc$, set
\[
\cS^*_{<\eta}[u]
=\{v\in\Pi\gd_\gc:
u\cup v\in\cS^*\text{ and }R(u\cup v)<\eta\}.
\]
For each such pair $(\gc,u)$, let $\eta(\gc,u)$ be the least $\eta<\theta$
such that the above set is stationary, if there is such $\eta$ and set $\eta(\gc,u)=0$ otherwise.
By definition, $|\cA|<\kappa<\theta$, and by  Claim~\ref{1n.12}(2),
for each $\gc\in\cA$, $|\cF_*\rest\gc|
\leq\lambda_\gc<\min(\gd_\gc)\leq\theta$. By regularity of $\theta$,
there are fewer than $\theta$ pairs $(\gc,u)$ with $\gc\in\cA$ and
$u\in\cF_*\rest\gc$. Hence we can choose $\eta_*<\theta$ such that
$\eta(\gc,u)<\eta_*$ for every such pair.
For $\gc\in\cA$, set
\[
B_\gc=
\{u\in\cF_*\rest\gc:
\cS^*_{<\eta_*}[u]\text{ is }
(\gd_\gc,\kappa)\text{-stationary}\}.
\]
By our assumption $\cS_{<\eta_*}$ is non-stationary, hence by Claim~\ref{d8}(3),  $B_\gc$ is not stationary in $\Pi\gc$.  Let $\cK_\gc$
be an
$(\gc,\kappa)$-club$^1$  disjoint from $B_\gc$.
Set
\[
\cG=
\cF_*\cap
\bigcap_{\gc\in\cA}
\operatorname{Lift}_{\ga}(\cK_\gc).
\tag{5.2}
\]
Since $|\cA|<\kappa<\min(\ga)$, by Observation~\ref{1.5} and
Theorem~\ref{1n.14}(4), $\cG$ is an
$(\ga,\kappa)$-club, and hence
$
\cS'=\cS^*\cap\cG
$
is stationary.
By Theorem~\ref{c9},applied to $\cS'$ and $R$, we can find
$\gamma<\theta$ and a finite set
$\Lambda\subseteq\ga\cap\theta$ such that
$
P=\cS'_{<\gamma}\rest\gd_\Lambda
$
is $(\gd_\Lambda,\kappa)$-stationary$^2$, where
$
\gd_\Lambda=\ga\backslash\gb_\Lambda.
$
  By definition of the cut system,
there is $\gc\in\cA$ such that
$
\gb_\Lambda\subseteq\gc,
$
and then $\gd_\gc\subseteq\gd_\Lambda$.
Using Theorem~\ref{1n.14}(4), it is easy to see that
$
Q=P\rest\gd_\gc
=\cS'_{<\gamma}\rest\gd_\gc
$
is $(\gd_\gc,\kappa)$-stationary.
Since $\cS'\subseteq\cF_*$, we clearly have
$
Q=
\bigcup_{u\in\cF_*\rest\gc}
\cS'_{<\gamma}[u].
$
Since $|\cF_*\rest\gc| \leq \lambda_\gc<\min(\gd_\gc)$, it follows from Observation~\ref{1.5}
that for some $u\in\cF_*\rest\gc$,
\[
\cS'_{<\gamma}[u]\text{ is }
(\gd_\gc,\kappa)\text{-stationary}.
\]
This implies that $\eta(\gc,u)\ne0$. By the choice
of $\eta_*$,  $\cS^*_{<\eta_*}[u]$ is stationary, hence
$u\in B_\gc$.
Let $v\in\cS'_{<\gamma}[u]$.  Then
$u\cup v\in\cS'\subseteq\cG$, thus by  (5.2),
$u\in\cK_\gc$.  This contradicts
$B_\gc\cap\cK_\gc=\emptyset$ and completes the proof.
\end{PROOF}

\begin{corollary}
\label{d15}
Let $\theta\in\ga$.
\begin{enumerate}
\item Assume
$
C_\theta=
\{\sigma\in\ga\cap\theta:
\pcf(\ga\cap(\sigma+1))=\ga\cap(\sigma+1)\}
$
is cofinal in $\ga\cap\theta$.  Then every regressive map
$R:\cS\longrightarrow\theta$ on an $(\ga,\kappa)$-stationary set is
bounded on a stationary subset of the full product.

\item Assume for all $\sigma\in\ga\cap\theta$ such that $\ga\cap\sigma\ne\emptyset$, we have
$\max\pcf(\ga\cap\sigma)<\theta$
and  that $\ga\cap\theta$ has a largest member.  Then the same
conclusion holds.
\end{enumerate}
\end{corollary}

\begin{PROOF}{\ref{d15}}
(1). If $\ga\cap\theta=\emptyset$, then $\theta=\min(\ga)$ and
the result follows from Theorem~\ref{c4}.  Thus
suppose that $\ga\cap\theta\ne\emptyset$.
For $\sigma\in C_\theta$, set
$
\gc_\sigma=\ga\cap(\sigma+1)
$
and
$
\gd_\sigma=\ga\backslash\gc_\sigma.
$
By the definition of $C_\theta$,
$\gc_\sigma=\pcf(\gc_\sigma)$ and
$\max\pcf(\gc_\sigma)=\max(\gc_\sigma)=\sigma$.
Moreover, $\gd_\sigma=\pcf(\gd_\sigma)$,
and $\sigma<\min(\gd_\sigma).$
Thus every $\gc_\sigma$ is an admissible cut below $\theta$.
The family
$
\cA=\{\gc_\sigma:\sigma\in C_\theta\}
$
has cardinality at most $|\ga|<\kappa$ and it is clearly  cofinal in the sense of
Definition~\ref{d1}(2).
Now the result follows from
Theorem~\ref{d13}.

(2). Let $C_\theta$ be defined as in clause (1) and set $\sigma=\max(\ga\cap\theta)$. We show that $\sigma \in C_\theta$, and hence $C_\theta$ is cofinal in
$\ga\cap\theta$, which by (1) completes the proof.
Set
$\gb=\ga\cap\sigma$ and $\gc=\ga\cap\theta=\gb\cup\{\sigma\}$.
If $\gb=\emptyset$, then $\pcf(\gc)=\{\sigma\}=\gc$.  Otherwise
$\pcf(\gc)=\pcf(\gb)\cup\{\sigma\}$,
and
$\max\pcf(\gb)<\theta$.  Since
$\pcf(\gb)\subseteq\pcf(\ga)=\ga$ and $\sigma$ is the largest member
of $\ga$ below $\theta$, $\pcf(\gc)=\gc$.
Thus $\sigma\in C_\theta$, so $C_\theta$ as claimed.
\end{PROOF}

{\bf AI Declaration.} The results in the paper are all due to the authors. The first author used AI to assist with exposition, proof assistance and proof reviews.

\end{document}